\documentclass[12pt, leqno]{article}
\usepackage{pdflscape}
\usepackage{amsmath,amsfonts,amssymb,wasysym,mathrsfs}
\usepackage[utf8]{inputenc}
\usepackage{shapepar}
\usepackage{graphicx}
\usepackage{amssymb, graphics}
\usepackage{bbm}
\usepackage{cancel}
\usepackage{mathtools}
\usepackage[normalem]{ulem}%
\usepackage{hyperref}
\usepackage{ifpdf} 
\usepackage{xcolor}
\newcommand{\R}{{\mathbb R}}
\newcommand{\vp}{\varphi}
\newcommand{\ve}{\varepsilon}

\newcommand{\ren}{{\mathbb R}^N}

\newcommand{\be}[1]{\begin{equation}\label{#1}}
\newcommand{\ee}{\end{equation}}

\newcommand{\prf}{\par\smallskip\noindent{\sl Proof. \/}}
\newcommand{\finprf}{\unskip\null\hfill$\;\square$\vskip 0.3cm}

\newenvironment{proof}{\prf}{\finprf}
\newtheorem{theorem}{Theorem}[section]
\newtheorem{lemma}{Lemma}[section]
\newtheorem{corollary}[theorem]{Corollary}
\newtheorem{proposition}[theorem]{Proposition}
\newtheorem{remark}[theorem]{Remark}

\numberwithin{equation}{section}
\newcommand{\nc}{\normalcolor}

\newcommand{\red}{\color{red}}
\newcommand{\magenta}{\color{magenta}}
\newcommand{\violet}{\color{violet}}

\def\qed{\,\unskip\kern 6pt \penalty 500
\raise -2pt\hbox{\vrule \vbox to8pt{\hrule width 6pt
\vfill\hrule}\vrule}\par}
\definecolor{darkblue}{rgb}{0.05, .05, .65}
\definecolor{darkgreen}{rgb}{0.1, .65, .1}
\definecolor{darkred}{rgb}{0.8,0,0}
\newcommand{\bc}{\color{blue}}

\newcommand{\nlc}{\normalcolor}
\begin{document}
\title{\textbf{ Self-similar solutions and asymptotic behaviour for anisotropic diffusion in
the mixed regime}\\[7mm]}

\author{
\Large  Filomena Feo\footnote{Dipartimento di Ingegneria, Universit\`{a} degli Studi di Napoli
\textquotedblleft Parthenope\textquotedblright, Centro Direzionale Isola C4
80143 Napoli, \    E-mail: {\tt filomena.feo@uniparthenope.it}}  \,, \quad
\Large Juan Luis V\'azquez \footnote{Departamento de Matem\'aticas, Universidad Aut\'onoma de Madrid, 28049 Madrid, Spain. \newline
E-mail:
{\tt juanluis.vazquez@uam.es}} \,,
\\[8pt] \Large  and
 \ Bruno Volzone \footnote{Dipartimento di Matematica, Politecnico di Milano,Piazza Leonardo da Vinci 32, 20133 Milano, Italy. \    E-mail: {\tt bruno.volzone@polimi.it}}
}

\date{ \today } 

\maketitle

\begin{abstract}
In this paper we explore the theory of the anisotropic porous medium equation in the mixed diffusion case that combines fast exponents $m_i<1$, linear exponents $m_i=1$, and slow exponents $m_i>1$. After revising the basic theory, we prove the existence of self-similar fundamental solutions (SSFS) of the equation posed in the whole Euclidean space. Each of such solutions  is uniquely determined by its mass. 
 The solution has compact support with respect to the slow space variables.
In dimensions two and three, we prove the infinite propagation along the linear and the fast directions. 

We also obtain the sharp asymptotic behaviour of all finite mass solutions in terms of the family of self-similar fundamental solutions.
\end{abstract}

\setcounter{page}{1}



\noindent { \ }

\

\numberwithin{equation}{section}


\section{Introduction}\label{sec.intro}%

We consider the \emph{anisotropic porous medium equation} (APME)
\begin{equation}\label{APM}
u_t=\sum_{i=1}^N(u^{m_i})_{x_i x_i}\quad \mbox{in  } \ \quad Q:=\mathbb{R}^N\times(0,+\infty)
\end{equation}
in dimension $N\geq2$ with exponents $m_i>0$ for $i=1,...,N$.  In case all exponents are the same we recover the well-known isotropic porous medium equation
$$
u_t=\Delta u^m, \quad m>0\,,
$$
which for $m=1$ is just the classical heat equation. The isotropic cases have been extensively  studied in the literature, see \cite{DK07,  Vlibro, VazSmooth, WZYL}. There is an extensive list of references in the larger field of nonlinear diffusion both in theory and applications, cf.  for instance \cite{DiB93}.
 There are not  many  papers on the anisotropic case of Eq. \eqref{APM}, although it has a clear physical
motivation in  the modelling of  fluid dynamics in anisotropic porous media \cite{Bear72}. Thus, if the conductivities of the media
are different in the different directions, the constants $m_i$ in (1.1) may be different from each other.  As early references to our problem we have found \cite{Ke86, LOx}. Detailed analysis that was useful for us is found later in papers by Song et al. \cite{S01, S01bis, JS05, JS06}.

We will consider solutions to the Cauchy problem for \eqref{APM} with nonnegative initial data
\begin{equation}\label{IC}
u(x,0)=u_0(x), \quad x\in \R^{N}.
\end{equation}
We assume throughout that $u_0\in L^1(\mathbb{R}^N)$, $u_0\ge 0$, and denote by  $M:=\int_{\mathbb{R}^N} u_0(x)\,dx$
its total mass. Initial data with finite mass are the natural framework for many physical models and are the only class considered in this paper. Accordingly, we restrict our attention to nonnegative initial data and nonnegative solutions.\nc

 $\bullet$ In a previous paper \cite{FVV23} we have studied the fast diffusion case where $0<m_i<1$ for all $i=1,...,N$. This is called the fast diffusion range. A rather complete theory based on self-similarity was developed  under the extra restriction
\begin{equation}\label{H2}\tag{H2}
\sum_{i=1}^N m_i> N-2,
\end{equation}
usually written as \ $ \overline{m}>m_c=(N-2)/N,$ where $\overline{m}<1$ is the average of the exponents,
\begin{equation}\label{m bar}
\overline{m}=\frac1{N}{\sum_{i=1}^N m_i}.
 \end{equation}
 Note that $m_c=0 < \overline{m}<1$ for $N= 2$. This study leaves open the alternative case where $N>2$ and $\sum_{i=1}^N m_i\le  N-2$ when $0<m_i<1$ (called very fast diffusion case), where the same self-similarity analysis and its consequences do not apply. In \cite{Vaz24},  the very singular solutions in the fast diffusion regime as studied for our equation.

 $\bullet$ In a second paper \cite{FVV25} we focussed our attention on the slow  diffusion case where $m_i>1$ for all $i=1,...,N$ (i.e., slow diffusion applies in all directions). Condition \eqref{H2} is automatically fulfilled, but  we needed to impose an extra condition to eliminate large anisotropies
 \begin{equation}\label{H3}\tag{H3}
m_i<\overline{m}+2/N  \qquad \text{ for all } i=1,...,N,
\end{equation}
where $\overline{m}>1$ is again the average of all the exponents. This condition controls from above all the anisotropies  $m_i-\overline{m}$. Observe that condition \eqref{H3} is implied by \eqref{H2} when the exponents are all of fast type.

\medskip

\subsection {\bf The mixed case}  In this paper \nc  we want to discuss  the general case where there appear exponents of at least two of the three possible types: fast ($m_i<1$), linear ($m_i=1$) and slow ($m_i>1$). This can be written in the form:
\begin{equation}\label{H1}\tag{H1}
\min_i m_i\leq1 \quad \max_i m_i\geq1, \quad \min_i m_i\neq\max_i m_i.
\end{equation}
The most interesting occurrence is when we find both fast and  slow exponents.

We  need to \nc introduce some notation. We assume that there are $N_1\geq0$ exponents $m_i<1$, $N_2\geq0$ exponents $m_i=1$, and $N_3\geq0$ exponents $m_i>1$. Then $N_1+N_2+N_3=N$, and under our assumption \eqref{H1} at least two among $N_1,N_2,N_3$ are not zero.
By ordering the exponents in a increasing way we may assume that \nc
 $m_i<1$ for $i=1,\cdots,N_1$ (if $N_1\neq0$), $m_i=1$ for $i=N_1+1,\cdots,N_1+N_2$ (if $N_2\neq0$) and $m_i>1$ for $i=\violet N_1+ \nc N_2+1,\cdots,\violet N \nc$ (if $N_3\neq0$).  We also label the index classes
$$
I_1=\{1, \cdots,{N_1}\}, \quad I_2=\{ {N_1+1}, \cdots,{N_1+N_2}\} , \quad I_3=\{{N_1+N_2+1},\cdots,{N}\},
$$
and we also write $y=(\hat y_1,\hat y_2,\hat y_3),$ where
$$
\hat y_1=(y_1, \cdots, y_{N_1})
\in \mathbb{R}^{N_1},
\quad \hat y_2=(y_{N_1+1}, \cdots, y_{N_1+N_2})\in \mathbb{R}^{N_2},
$$
$$
 \quad \hat y_3 =(y_{N_1+N_2+1}, \cdots, y_{N})\in \mathbb{R}^{N_3},
$$
with the obvious modification in the case where some of $N_1$, $N_2$, and $N_3$ are zero.

\medskip

\noindent $\bullet$ In order to extend the theory of both previous papers we need two conditions similar to what was required before.
In some arguments (see for example Theorem \ref{P uniq  comp supp}), instead of \eqref{H2} we will require the modified form
 \begin{equation}\label{H2 bis}\tag{H2*}
\sum_{i=1}^{N} \min\{m_i,1\}>N-2.
\end{equation}
The condition \eqref{H2 bis} only depends on the fast variables $I_1$, since it is equivalent to $
\sum_{i\in I_1} m_i>N_1-2$.
The presence of an extra set $I_2$ of exponents  $m_i=1$ does not change condition \eqref{H2 bis}. 
However, if the set $I_3$ of slow exponents $m_1>1$ is not empty,  \eqref{H2 bis}  is a stronger restriction on the exponents than (H2).

Moreover, on the slow variables we will impose the already stated condition \eqref{H3} on limited anisotropy. 
These assumptions naturally appear in the analysis of self-similar solutions. In order to guarantee the continuity of the solutions (see \cite{BS19}), we also require that
\begin{equation}\label{H4}\tag{H4}
\min_i m_i\geq m_c.
\end{equation}
We point out that \eqref{H4} guarantees \eqref{H2 bis}. In \cite{CHSS26} (see also the references therein), the authors establish local H\"{o}lder continuity for nonnegative solutions of a suitable double nonlinear equation under restrictions on the anisotropic diffusion exponents that exclude the range considered here. \nc
 If sharper continuity results become available in future papers, our assumption \eqref{H4} may be replaced by the corresponding refined assumption. 

{\bf Outline of the work.} Even if the main purpose of the article is to present our results on the joint influence of fast and slow diffusion effects in the same equation, we devote  the opening sections to review the basic theory developed in previous papers to confirm its validity. Thus, Section \ref{preliminaries} revisits the existence and properties of self-similar solutions.
Section \ref{ssec.prelim2} deals with the  construction of a class of weak solutions and its main properties, like uniqueness, bounded and comparison. Again, both sections rest upon known material.

We enter in Section \ref{sec.exfs} into the existence and uniqueness of the self-similar fundamental solution (SSFS), a delicate subject where the interaction is felt. The  upper barrier for the rescaled flow of Subsection \ref{sec.upper} reflects the joint behaviour. Next, we establish the attractive character of the SSFS in the asymptotic study of Section \ref{sec.asymp}.

We arrive at the examination of the properties of finite or infinite propagation depending on the directions. The fact that for a compactly supported initial we get a solution that propagates with compact support the slow directions is already solved in Proposition
\ref{Lemma cont supp}. The property of infinite propagation along linear or fast direction is discussed in Section \ref{ssec.posit}. This is the main purpose of the paper.  A section on comments and open problems closes the paper. Numerical evidence is given\nc.



\section{Preliminaries}\label{preliminaries}

This section reviews material on self-similarity that was essentially contained in \cite{FVV23}. In this section we assume that \eqref{H1}, \eqref{H2} and \eqref{H3} are in force. 

\subsection{Self-similar solutions and self-similar profiles}\label{ssc.sss}

The self-similar solutions of equation \eqref{APM} are solutions having the form
\begin{equation}\label{sss}
U(x,t)=t^{-\alpha}F(t^{-a_1}x_1,..,t^{-a_N}x_N)
\end{equation}
with suitable constants $\alpha>0$ and $a_1,..,a_n\ge 0$ and a suitable profile $F$. Recalling that we consider only nonnegative solutions that enjoy the mass conservation property (see Corollary \ref{P cons massa})\nc, we easily get that $\alpha=\sum_{i=1}^{N}a_i$. Putting $a_i=\sigma_i \alpha$ and inserting formula \eqref{sss} into equation \eqref{APM}, we determine in a unique way the values for the exponents \ $\alpha$ and $\sigma_i$ by ensuring that the times variable cancels out (that is when $\alpha(m_i-1)+2 a_i=1$ for all $i$). This happens for the precise values (a lucky fact):
\begin{equation}\label{alfa}
\alpha=\frac{N}{N(\overline{m}-1)+2},
\end{equation}
where $\overline{m}$ is defined in \eqref{m bar} and 
\begin{equation}\label{ai} \ 
 \sigma_i= \frac{1}{N}+ \frac{\overline{m}-m_i}{2}.
\end{equation}

 We still have to find the profile $F$, but let us make a comment first.
Observe that Condition \eqref{H2} guarantees that $\alpha>0$. Then the self-similar solution will decay in time in maximum value like a power of time. This is a typical feature of many diffusion processes. On the other hand, the $\sigma_i $ exponents control the expansion of the solution in the different coordinate directions with time. Condition \eqref{H3} on the $m_i$  ensures that $\sigma_i> 0$, i.e the self-similar solution expands as time passes, or at least does not contract, along any of the space coordinate variables. 

\noindent $\bullet$ Finally, the \sl profile function \rm $F(y)$   must satisfy the following nonlinear anisotropic stationary equation in $\mathbb{R}^N$:
\begin{equation}\label{StatEq}
\sum_{i=1}^{N}\left[(F^{m_i})_{y_iy_i}+\alpha \sigma_i\left( y_i F\right)_{y_i}
\right]=0.\end{equation}
This is a direct consequence of Equation \eqref{APM}.

\begin{proposition}
Under assumptions \eqref{H1}, \eqref{H2} and \eqref{H3}, $U(x,t)$ is a self-similar solution to \eqref{APM} of the form \eqref{sss} where $a_i=\alpha \sigma_i$ for all $i=1,\cdots,N$ and $\alpha$ and $\sigma_i$ satisfy \eqref{alfa} and \eqref{ai} if  and only if its profile $F$ satisfies the stationary equation \eqref{StatEq}. Moreover, $\int_{\mathbb{R}^N} U(x,t)\, dx =\int_{\mathbb{R}^N} F(y)\, dy=M$ \ {\rm for all} $t>0.$
\end{proposition}

 As far as we know, there is no comparable explicit solution in the anisotropic equations, a difficulty of the theory. It is easy to show that self-similar solutions of the type  \eqref{sss} are fundamental solutions to \eqref{APM}, in the sense that they take a Dirac mass as initial trace.

 \begin{lemma}\label{selfsimarefundsolut}
 Under assumptions \eqref{H1}, \eqref{H2} and \eqref{H3}, let $U(x,t)=t^{-\alpha}F(t^{-a_1}x_1,..,t^{-a_N}x_N)$ be the self-similar function  defined in \eqref{sss}, where $a_i=\alpha \sigma_i$ for all $i=1,\cdots,N$, and also $\alpha$ and $\sigma_i$ satisfy \eqref{alfa} and \eqref{ai}, then $U$ is  a fundamental solution of the Cauchy Problem \eqref{APM}-\eqref{IC} if \ $F\ge0$,  $F\in L^1(\ren)$ and it satisfies equation \eqref{StatEq}.
 \end{lemma}

\subsection{Self-similar parabolic variables}\label{subs.sspv}

 In many arguments of the paper it will be very useful to zoom the original solution according to the self-similar exponents \eqref{alfa}-\eqref{ai}. The change of variables is
 \begin{equation}\label{NewVariables}
v(y,\tau)=(t+t_0)^\alpha u(x,t),\quad \tau=\log (t+t_0),\quad y_i=x_i(t+t_0)^{-\sigma_i\alpha} \quad i=1,..,N,
\end{equation}
with $\alpha$ and $\sigma_i$ are defined in \eqref{alfa}-\eqref{ai}.
\begin{lemma}
If $u(x,t)$ is a solution (resp. supersolution, subsolution) of \eqref{APM}, then $v(y,\tau)$ is a solution (resp. supersolution, subsolution) of
\begin{equation}\label{APMs}
v_\tau=\sum_{i=1}^N\left[(v^{m_i})_{y_i y_i}+\alpha \sigma_i \left(\,y_i\,v\right)_{y_i}\right] \quad \text{ in \quad }\mathbb{R}^N\times(\tau_0,+\infty).
\end{equation}
\end{lemma}
Observe that the rescaled equation does not change with the time-shift $t_0$ (in general $t_0=0$ or $t_0=1$), but the initial value of the new time does, $\tau_0 = \log(t_0)$. In particular if $t_0 = 0$ then $\tau_0 =-\infty$ and the $v$-equation is defined for all $\tau\in \mathbb{R}$.

We stress that this change of variables preserves the $L^1$ norm:
 $$\int_{\mathbb{R}^N}v(y,\tau) \, dy=\int_{\mathbb{R}^N}u(x,t) \, dx\quad \text{ if }\tau=\log (t+t_0)\quad  \forall t\geq t_0.$$


\subsection{Scaling and mass change}\label{sec scaling}

Equation \eqref{APM} is invariant under the following scaling transformation preserving the mass of the solution
\begin{equation}\label{scal.tr}
\widehat u(x,t)=k^{\alpha}\,u(k^{a_1}x_1,\cdots,  k^{a_N}x_N ,kt), \quad k>0,
\end{equation}
assuming that $\alpha (m_i-1)+2a_i=1$ for all $i$ hold and $\alpha=\sum_{i=1}^N a_i$ ( compare with Subsection \ref{ssc.sss}).

 It is important to notice that equation \eqref{APM} is also invariant under the scaling transformation that does not alter time:
\begin{equation*}
{\mathcal T}_k \,u(x,t)=k u(k^{-\nu_1}x_1,\cdots,  k^{-\nu_N}x_N ,t), \quad k>0,
\end{equation*}
that changes solutions into solutions  if  \ $m_i -2\nu_i= 1$ for all $i$. We stress that $\nu_i=(m_i-1)/2>0$ if $m_i>1$, $\nu_i=(m_i-1)/2<0$ if $m_i<1$ and $\nu_i=0$ if $m_i=1$.  The corresponding scaling for the $v$ solution is
\begin{equation}\label{Change mass.v}
 {\mathcal T}_k v(y,\tau)=k v(k^{-\nu_1}y_1, \cdots, k^{-\nu_N}y_N,\tau )\,.
\end{equation}
Therefore, the formula for the stationary solutions of \eqref{StatEq} is
\begin{equation}\label{Tk}
{\mathcal T}_k F(y)=F_k(y)=k F(k^{-\nu_1}y_1, \cdots, k^{-\nu_N}y_N)\,.
\end{equation}
The stationary equation is invariant under this transformation  if $\nu_i=(m_i-1)/2$ for all $i$. Note that this transformation changes the mass ({or the $L^1$ norm})
\begin{equation}\label{Change mass}
\int_{{\mathbb{R}^N}} F_k(y)dy= k\int_{{\mathbb{R}^N}} F(y_1\,k^{-\nu_1},\cdots, y_N\,k^{-\nu_N})\,dy=k^{\beta} \,\int_{{{\mathbb{R}^N}}} F(z)\,dz
\end{equation}
with
\begin{equation}\label{beta}
\beta=1+\sum_i\nu_i=1+N(\overline {m}-1)/2=\frac{N}{2}(\overline {m}-m_c)> 0 \quad  \text{(using assumption (H2))}.
\end{equation}
Hence, if $M_1$ is the mass of $F$, the new mass is $M_k=k^{\beta}M_1$. Same change of mass applies  to ${\mathcal T}_k \,u$  w.r.t. $u$.  This transformation will be used in the sequel to reduce the calculations with self-similar solutions to the case of unit mass.

We refer the reader to the fast diffusion analysis in \cite{FVV23} for proofs and more details related to all this section.

\section{Construction of solutions and main properties}\label{ssec.prelim2}

 Under assumptions \eqref{H1}, \eqref{H2}, and \eqref{H3} of the Introduction, the construction is rather standard and follows closely the arguments in \cite{FVV23,FVV25}. For the reader's convenience, we recall the main steps, as they will be used repeatedly in the sequel. In addition, we explain the role of the restrictive assumption \eqref{H2 bis} and \eqref{H4} highlighting why it is required and where it is used\nc.

\subsection{Construction of solutions by approximation   for  good $u_0$ }\label{ssec.approx}

\noindent {\bf Construction by upper approximation.}
 Let the nonnegative initial datum be taken in the class $u_0\in L^1(\ren)\cap L^\infty(\ren)$.
 Recalling that $Q:=\R^{N}\times (0,+\infty)$, $Q_T:=\R^{N}\times (0,T)$, we construct  an $L^1\cap L^\infty$ \sl weak energy solution \rm  $u$,
 in the sense that $u\in L^1(Q_T) \cap L^\infty (Q_T)$ for all $T>0$,  $\frac{\partial}{\partial x_{i}}u^{m_{i}}\in L^{2}(Q_T)$ \, for all $i=1,\cdots,N$  and $u$ satisfies
\begin{equation}\label{weak.ren}
\int_{0}^{\infty}\int_{\R^{N}}u\,\varphi_{t}\,dx\,dt=\sum_{i=1}^{N}\int_{0}^{\infty}\int_{\ren} (u^{m_{i}})_{x_{i}}\,\varphi_{x_{i}}dx\,dt
 -\int_{\ren}u_{0}(x)\varphi(x,0)dx,
\end{equation}
for all the test functions $\varphi\in C_{c}^{1}(\R^{N}\times [0,+\infty))$. These solutions enjoy the following \sl energy estimates\rm\,
\begin{equation}\label{Energywholespace bis}
\begin{split}
4 \sum_{j=1}^N\frac{m_im_j}{(m_i+m_j)^2}\int_0^T\int_{\ren}&\left|\frac{\partial}{\partial x_j}\left(u^{\frac{m_i+m_j}{2}}\right)\right|^2 \, dx\, dt
\\
\leq&\int_{\ren}\left[
\frac{1}{m_i+1}{u_0}^{m_i+1}
\right]\, dx
-
\int_{\ren}\left[
\frac{1}{m_i+1}{u}^{m_i+1}(x,T)
\right]\, dx
\end{split}
\end{equation}
for all $i=1,...,N$ and $T>0$. In particular we obtain
\begin{equation}\label{Energywholespace tris}
\int_0^T\int_{\ren}
\left|\frac{\partial}{\partial x_i}u^{m_i}\right|^2 \, dx\, dt
\leq\int_{\ren}\left[
\frac{1}{m_i+1}{u_0}^{m_i+1}
\right]\, dx
-
\int_{\ren}\left[
\frac{1}{m_i+1}{u}^{m_i+1}(x,T)
\right]\, dx
\end{equation}
for all $i=1,...,N$ and $T>0$.

\medskip

(i) \textit{Sequence of approximate Cauchy-Dirichlet problems in a box.}
As a first step we consider a sequence of approximate Cauchy-Dirichlet problems in the box $ D_n:=\{x\in \mathbb{R}^N:|x_i|<n\quad \forall i\}$ with an initial datum  ${u_0}_n\ge 0$, that is, a suitable approximation of $u_0$ in ${ D}_n(0)$.  We choose
\[
0\leq u_{0,n}\leq u_{0,n+1}\leq u_0
\quad\text{and}\quad
u_{0,n}\longrightarrow u_0
\text{ in }L^1(\mathbb R^N).
\]
\nc
These Cauchy-Dirichlet problems are not uniformly parabolic at the level $u=0$ because for $m_i\neq1$ the diffusion coefficients $m_iu^{m_i-1}$ go to zero or diverges (depending on the sign of $m_i-1$) when $u \to 0$. To overcome this difficulty we construct a sequence of approximate initial data $u_{0,n,\varepsilon}$ which do not take the value $u = 0$ by moving up the initial and boundary datum.
Then we consider the following sequence of approximate problems
\begin{equation}
\label{PCD appr}
\tag{$P_{n,\varepsilon}$}
\left\{
\begin{aligned}
    &(u_{n,\varepsilon})_t=
    \sum_{i=1}^N\left(a_\varepsilon^i(u_{n,\varepsilon})(u_{n,\varepsilon})_{x_i}\right)_{x_i} & \quad \text{in }Q_n:= D_n\times (0,+\infty), \\
    &u_{n,\varepsilon}(x,0)=u_{0,n,\varepsilon}(x) &\quad  \text{for } x\in D_n\nc , \\
   &u_{n,\varepsilon}(x,t)=\varepsilon &\quad  \text{for } x\in \partial D_n\nc , \ t\geq0,
\end{aligned}
\right.
\end{equation}
where $\varepsilon>0$, $a_\varepsilon^i(z)=m_{i}z^{m_{i}-1}$ for $z\in[\varepsilon, \sup u_{0}+\varepsilon]$ and $u_{0,n,\varepsilon}=u_{0n}+\varepsilon$.
We recall that we are assuming $u_0$ bounded.
The new diffusion coefficients $a_\varepsilon^i(u_{n,\varepsilon})$ are chosen to be bounded and uniformly bounded from below and the nonlinearities are such that $a_\varepsilon^i(z)=m_{i}z^{m_{i}-1}$ for $z\in[\varepsilon, \sup u_{0}+\varepsilon]$.

Since problem \eqref{PCD appr} is uniformly parabolic, we can apply  the standard quasilinear theory, see \cite{LSU}, to find a unique solution $u_{n,\varepsilon}(x,t)$, which is bounded from below by $\varepsilon>0$ in view of the Maximum Principle. Moreover, the solutions $u_{n,\varepsilon}$ in this step are $C^\infty(Q_n)$ by bootstrap arguments based on repeated differentiation and interior regularity results for parabolic equations. Using again the Maximum Principle we conclude that
 $\varepsilon\le u_{n,\varepsilon} \le \sup u_{0}+\varepsilon$.

In order to get energy estimates that are uniform in $\ve$ and $n$, we multiply the equation in \eqref{PCD appr} by $\eta_\varepsilon=u_{n,\varepsilon}^q-\varepsilon^{q}$ with $q=m_i$ for some $i$ (see \cite{FVV23} for more details).

\medskip

(ii)\textit{ Passage to the limit as $n\rightarrow\infty$}. We let the box $D_n$ expand into the whole space for fixed $\ve>0$. The family $\{u_{n,\varepsilon}: n\ge 1\}$ is uniformly bounded in $Q_n$ and also uniformly away from 0.
 We recall that each $u_{n,\varepsilon}$  is a non-negative solution of problem \eqref{PCD appr}. Since $u_{n,\varepsilon}(x,t)\leq u_{n+1,\varepsilon}(x,t)$ on the boundary of the cylinder $Q_n$,  applying the classical comparison principle we get \ $u_{n,\varepsilon}(x,t)\leq u_{n+1,\varepsilon}(x,t)\text{ \ in } Q_{n}$. Thus, we obtain the monotonicity of $u_{n,\varepsilon}$ in $n$ and we are able to pass to the limit as $n\rightarrow\infty$ and we can set (up to extending $u_{n,\varepsilon}(x,t)$ to $\ve$ out of $Q_{n}$)
 $$
u_\ve (x,t):=\lim_{n\to\infty} u_{n,\varepsilon}(x,t).
$$
and we can check that $u_\ve (x,t)$ is a solution of the Cauchy problem in $\mathbb{R}^N$ with initial datum $u_\varepsilon(x,0)=u_0(x)+\varepsilon$ (see \cite{FVV23} for more details). %

\medskip

(iv) \textit{ Passage to the limit as $\ve \to 0$}. We notice that the family $\{u_{\varepsilon}\}$ is monotone in $\ve$  by the construction of the initial data. Then we define the limit function
\begin{equation}\label{un}
u(x,t)=\lim_{\varepsilon\rightarrow0} u_\varepsilon(x,t)
\end{equation}
as a monotone limit in $ Q$ of bounded non-negative (smooth) functions. Moreover $u$ is an $L^2$ weak energy solution of \eqref{APM} with initial datum $u_0\in L^1(\mathbb{R}^N)\cap L^\infty(\mathbb{R}^N)$ and satisfies the energies estimates \eqref{Energywholespace bis}.

\begin{remark}\label{Remark 1} Let $u_0\in L^1(\ren)\cap L^\infty(\ren)$ and  $\Omega_n$ denote the bounded domain of the approximate problem
\eqref{PCD appr}. For every $p>0$, we may test the approximate
equation with $
    u_{n,\varepsilon}^{p}-\varepsilon^p$ obtaining
\begin{align} \label{Energy}
\sum_{i=1}^N
\frac{4pm_i}{(p+m_i)^2}
\int_0^T\int_{\Omega_n}
\left|
    \partial_{x_i}
    u_{n,\varepsilon}^{(p+m_i)/2}
\right|^2
\,dx\,dt\leq
\int_{\Omega_n}
\left[
    \frac{(u_{0,n}+\varepsilon)^{p+1}
          -\varepsilon^{p+1}}{p+1}
    -
    \varepsilon^p u_{0,n}
\right]dx.
\end{align}

Passing to the limits and using lower
semicontinuity, we obtain
\[
    \sum_{j=1}^N
    \frac{4pm_j}{(p+m_j)^2}
    \int_0^T\int_{\mathbb R^N}
    \left|
        \partial_{x_j}u^{(p+m_j)/2}
    \right|^2
    dx\,dt
    \leq
    \frac{1}{p+1}
    \int_{\mathbb R^N}u_0^{p+1}\,dx.
\]

Now fix $i\in\{1,\ldots,N\}$ and choose $p=p_i-1$, with $p_i>1$ we get
\nc

\begin{equation}\label{Energywholespace}
\int_0^T\int_{\ren}\left|\frac{\partial}{\partial x_i } u^{\frac{p_{i}-1+m_i}{2}}\right|^2\,dx\,dt\leq C_i\int_{\ren}u_0^{p_i}\,dx.
\end{equation}
for a solution $u$ of equation \eqref{APM} and a suitable constant $C_i>0$.
\end{remark}

Now we check the validity of $L^1$-contraction for the solutions of  \eqref{PCD appr}. In what follows we omit to write the indices $n$ and $\varepsilon$.

\begin{lemma}\label{L1 contraction per approssimate Rn}
Let $u_1$ and $u_2$ be two solutions to \eqref{PCD appr} living for a time interval $0\le t\le T$ with $T>0$ with respective initial data $u_{0,1}$ and $u_{0,2}$ in $L^{1}(D_n)\cap L^\infty(D_n)$ (we omit to write the index $n$ and $\varepsilon$). Suppose that $u_{1}\le u_{2}$ on $\partial D_n$. Then the contraction result holds:
\begin{equation}\label{L1_contr Rn}
\int_{D_n} (u_1(t)-u_2(t))_+\,dx\le \int_{D_n} (u_{0,1}-u_{0,2})_+\,dx\,.
\end{equation}
In particular, if $u_{0,1}\le u_{0,2}$ for a.e. $x\in D_n$, then for every $t>0$ we have $u_1(t)\le u_2(t)$ for all $x\in D_n$ and $t>0$.
\end{lemma}
For the proof see Lemma \ref{L1 contraction per approssimate} below.

The same construction works to obtain solutions in a bounded or unbounded spatial domain $\Omega$ with smooth boundary. The approximate problems \eqref{PCD appr} is replaced by
  \begin{equation}
\label{PCD appr bis}
\tag{$P'_{n,\varepsilon}$}
\left\{
\begin{aligned}
    &(u_{n,\varepsilon})_t=
    \sum_{i=1}^N\left(a_\varepsilon^i(u_{n,\varepsilon})(u_{n,\varepsilon})_{x_i}\right)_{x_i} & \quad \text{in } \Omega\cap D_n\times (0,+\infty), \\
    &u_{n,\varepsilon}(x,0)=u_{0,n,\varepsilon}(x) &\quad  \text{for } x\in \Omega \cap D_n\nc , \\
   &u_{n,\varepsilon}(x,t)=\varepsilon &\quad  \text{for }  x\in \partial (\Omega \cap D_n)\nc , \ t\geq0,
\end{aligned}
\right.
\end{equation}
where $\varepsilon>0$, $a_\varepsilon^i(z)=m_{i}z^{m_{i}-1}$ for $z\in[\varepsilon, \sup u_{0}+\varepsilon]$ and $u_{0,n,\varepsilon}=u_{0n}+\varepsilon$. The $L^1$-contraction for the solutions of  \eqref{PCD appr bis} is given in the following lemma, where we omit to write the indices $n$ and $\varepsilon$.

\begin{lemma}\label{L1 contraction per approssimate}
 Let $\Omega$ be a bounded or unbounded spatial domain with smooth boundary.
 Let $u_1$ and $u_2$ be two solutions to \eqref{PCD appr bis} (we omit to write here the  indices $n$ and $\varepsilon$\nc) defined in $\Omega\cap D_n$ living for a time interval $0\le t\le T$ with $T>0$ with respective initial data $u_{0,1}$ and $u_{0,2}$ in $L^{1}(\Omega\cap D_n)\cap L^\infty(\Omega\cap D_n)$ (we omit to write the indices $n$ and $\varepsilon$). Suppose that $u_{1}\le u_{2}$ on $\partial(\Omega\cap D_n)$. Then the contraction result holds:
 \begin{equation}\label{L1_contr appr}
\int_{\Omega \cap D_n} (u_1(t)-u_2(t))_+\,dx\le \int_{\Omega \cap D_n} (u_{0,1}-u_{0,2})_+\,dx\,.
\end{equation}
\end{lemma}

\noindent {\sl Proof of the lemma.}
 Let $p=p(s)$  be a smooth approximation of the positive part of the sign function $\text{sign}(s)$, with $p(s)=0$ for $s\leq0$, $0\leq p(s)\leq 1$ for all $s\in\R$ and $p^{\prime}(s)\geq0$ for all $s\geq0$. Let us multiply \eqref{APM} by
\ $\varphi(x,t)=p(u_1-u_2)$ \ and integrate over $\Omega\cap D_n$, for each solution $u_{1}$, $u_{2}$. After subtracting the resulting equations,  we then have
\[
\int_{\Omega \cap D_n}(u_{1}-u_{2})_{t}\, p(u_{1}-u_{2})\,dx=\sum_{i=1}^N\int_{\Omega \cap D_n }(u_{1}^{m_i}-u_{2}^{m_{i}})_{x_i x_i\,}p(u_1-u_2)\,)dx.
\]
 The rest of the proof proceeds as in Lemma 2.1 of \cite{FVV23}.
\hskip 15cm\qed

\smallskip
We emphasize that the comparison argument of
Lemma~\ref{L1 contraction per approssimate} remains valid when the
two solutions are replaced, respectively, by a weak subsolution and
a weak supersolution of \eqref{APM}, provided that their initial and
lateral boundary data are ordered. This version of the comparison
principle will be used repeatedly in the proofs of several key
results below.
\nc


\subsection{Alternative construction, uniqueness, and mass conservation }\label{sec mass cons}
\noindent {\bf Construction by lower approximation.}
Beginning by the approximate construction $ u_{n,\varepsilon}$ obtained at the start of in this subsection we may change the order of the limits, we may pass to the limit first as $\ve \to 0$ and then as $n\rightarrow\infty$ we get a solution $u_*$ such that $u_*\leq u$, where $u$ is the solution built in the previous subsection.
We stress that previous propositions are proved for the solutions $u$ (built passing to the limits first as $n\rightarrow\infty$ and then as $\ve \to 0$), but it also holds for solutions $u_*$ ( built passing to the limits first as $\ve \to 0$ and then as $n\rightarrow\infty$).

\subsubsection{Mass conservation via  local mass estimates, Uniqueness}

We have previously obtained the  solution of  the Cauchy Problem  \eqref{APM}-\eqref{IC} by two different constructions, hence we worry about the question of uniqueness. This  will be  consequence about the next theorem  comparison of ordered solutions, where we use the more restrictive assumption  \eqref{H2 bis}.

\begin{theorem}\label{P uniq  comp supp}
Let us assume that \eqref{H2 bis} also holds.
Let  $u_1,u_2$  be two nonnegative constructed solutions  (with one of the two constructions) of the Cauchy problem with nonnegative bounded $L^{1}$ data, such that $u_{1}\geq u_{2}$ for all $x\in\R^{N}$ and $t>0$. If
$$\int_{\mathbb{R}^N} \left(u_1(x,0)-u_2(x,0\nc )\right)\, dx=M_0 \geq 0,
$$
then for every $t>0$ we get
\begin{equation}\label{masscons}
\int_{\mathbb{R}^N} \left(u_1(x,t)-u_2(x,t)\right)\, dx= \int_{\mathbb{R}^N} \left(u_1(x,0)-u_2(x,0)\right)\, dx=M_0.
 \end{equation}
In particular, when $u_{1}$ and $u_{2}$ have the same nonnegative $L^{1}$ initial datum $u_{0}$, then $u_{1}=u_{2}$.

\end{theorem}

 In particular it follows  that the mass is preserved assuming \eqref{H2 bis}\nc.
\begin{corollary} \label{P cons massa}
For any  constructed solution $u\ge 0$ under the assumptions of Theorem \ref{P uniq  comp supp} , the mass conservation law holds for all $t>0$:
 \begin{equation}\label{masscons2}
\int_{\mathbb{R}^N} u(x,t)\, dx= \int_{\mathbb{R}^N} u(x,0)\, dx.
\end{equation}
\end{corollary}

 Finally, we establish the uniqueness of the two constructions when \eqref{H2 bis} is in force.
\begin{corollary} Under the assumptions of the Theorem \ref{P uniq  comp supp}\nc, let $u$ be the solution constructed in Subsection \ref{ssec.approx} by upper approximation and let $u_*$  be   the solution obtained by lower \nc approximation. Then  $u_*=u$.
\end{corollary}

\begin{proof}
By approximation argument is enough to prove the theorem when $u_0\in L^1(\mathbb{R}^N)\cap L^\infty(\mathbb{R}^N)$. We know that $
    0\leq u_j\leq L$
and by Proposition \ref{decay of the $L^p$}
\[
\|u_j(t)\|_{L^1(\mathbb R^N)}
    \leq
\|u_j(0)\|_{L^1(\mathbb R^N)} \quad
    \forall t>0 \qquad j=1,2.
\]
We choose suitable test functions. Let
$\psi(s)=\exp\bigl(1-\sqrt{1+s^2}\bigr)$. We have
$0<\psi\leq1$ and $
    |\psi''|\leq C\psi$.
Fix $\eta>0$. For every $i\in I_2\cup I_3$, choose a scale $A_i>0$
such that $
    \frac{C}{A_i^2}\leq\eta$
and then $\varphi_i(x_i)=\psi\left(\frac{x_i}{A_i}\right)
$
satisfies $
    |\varphi_i''(x_i)|
    \leq \eta\varphi_i(x_i).
$
We set
\[
    \phi_2(\widehat x_2)\phi_3(\widehat x_3)
    =
    \prod_{i\in I_2\cup I_3}
    \psi\left(\frac{x_i}{A_i}\right).
\]

Let $\zeta\in C^\infty_c(\mathbb R)$ satisfy $
    0\leq\zeta\leq1$
and let $\zeta=1$ in a neighbourhood of the origin. We choose its
vanishing order sufficiently large that
\[
    \int_{\mathbb R}
    \left|
        \zeta(s)^{-m_i}\zeta''(s)
    \right|^{1/(1-m_i)}
    \,ds<\infty
    \qquad\text{for every }i\in I_1.
\]
We take
\[
    \phi_1(\widehat x_1)
    =
    \prod_{j\in I_1}
    \zeta\left(\frac{x_j}{L_j}\right).
\]
where $
    L_j=\Lambda^{(1-m_j)/2}$ for $j\in I_1$ with $\Lambda>1$.
Empty products, as well as their integrals, are understood to be
equal to one. Finally, we take $$
\phi(x)=\phi_1(\widehat x_1)\phi_2(\widehat x_2)\phi_3\widehat x_3),
$$ and we consider
   $$ X(t)=\int_{\mathbb R^N}(u_1(x,t)-u_2(x,t))\phi(x)\,dx.
$$
Although
$\phi_2$ and $\phi_3$ are not compactly supported, the function $\phi$ can be
used as a test function by approximation. Indeed, let
$\chi_R\in C^\infty_c(\mathbb R^{N_2+N_3})$ be such that $
    0\leq\chi_R\leq1$ and 
$\chi_R\longrightarrow1$. We first test with
$   \phi_R=\phi\chi_R.
$
The support of $\phi_1$ is bounded in the fast variables, while
$\phi_2$ and $\phi_3$, together with their derivatives, decay exponentially in the
other variables.
Therefore the function
\[
    X_R(t)
    =
    \int_{\mathbb R^N}
    \bigl(u_1(x,t)-u_2(x,t)\bigr)\phi_R(x)\,dx
\]
satisfies
\begin{equation}\label{eq:X-prime bis}
\begin{aligned}
    X_R'(t)
    =
    \sum_{i=1}^N
    \int_{\mathbb R^N}
    \bigl(u_1^{m_i}-u_2^{m_i}\bigr)
    \partial_{ii}\phi_R\,dx.
\end{aligned}
\end{equation}
for almost every $t\in(0,T)$, where is a fixed arbitrary $T>0$.  Indeed, since $u_0\in L^1(\mathbb{R}^N)\cap L^\infty(\mathbb{R}^N)$, then since  $u_1$ and $u_2$ are energy solutions. Moreover, since
\[
u_t = \nabla \cdot V,
\qquad \text{ with }
V_i = (u^{m_i})_{x_i},
\]
and the energy estimates \eqref{Energywholespace bis} imply that the components of $V$ are bounded in $L^2(\mathbb{R}^N\times (0,T))$, it follows that $
u_t \in L^2\bigl(0,T;H^{-1}(B_R)\bigr)$,
where $B_R$ contains the support of the cutoff function $\phi_R$.
Therefore, since $\phi_R\in H_0^1(B_R)$, the function $X_R(t)$
belongs to $W^{1,2}(0,T)$ and is therefore absolutely continuous.
Moreover, for almost every $t\in(0,T)$, \eqref{eq:X-prime} holds and  for every $0\leq s<t\leq T$,
\begin{equation}\label{eq:XR-integrated}
    X_R(t)-X_R(s)
    =
    \int_s^t
    \sum_{i=1}^N
    \int_{\mathbb R^N}    \bigl(u_1^{m_i}-u_2^{m_i}\bigr)
    \partial_{x_ix_i}\phi_R\,dx\,d\tau.
\end{equation}

The compact approximations can be chosen so that
\[\partial_{x_ix_i}\phi_R
    \longrightarrow
\partial_{x_ix_i}\phi
    \qquad\text{in }L^1(\mathbb R^N)
\]
for every $i$. Indeed, $\phi_1$ has compact support in the fast
variables, whereas $\phi_2$, $\phi_3$, and their derivatives decay
exponentially in the other variables.
Since $
    |u_1^{m_i}-u_2^{m_i}|
    \leq 2L^{m_i}$,
we have
\[
\begin{aligned}
&\left|
    \int_{\mathbb R^N}
    \bigl(u_1^{m_i}-u_2^{m_i}\bigr)
    \bigl(\partial_{x_ix_i}\phi_R-\partial_{x_ix_i}\phi\bigr)\,dx
\right|\leq
    2L^{m_i}
    \left\|
\partial_{ii}\phi_R-\partial_{x_ix_i}\phi
\right\|_{L^1(\mathbb R^N)}
\longrightarrow0.
\end{aligned}
\]
Moreover, dominated convergence gives $X_R(t)\longrightarrow X(t)$ for every $t\in[0,T]$.
We may therefore pass to the limit in
\eqref{eq:XR-integrated} and obtain
\begin{equation}\label{eq:X-integrated}
    X(t)-X(s)
    =
    \int_s^t
    \sum_{i=1}^N
    \int_{\mathbb R^N}    \bigl(u_1^{m_i}-u_2^{m_i}\bigr)
\partial_{x_ix_i}\phi\,dx\,d\tau.
\end{equation}
It follows that $X$ is absolutely continuous and
\begin{equation}\label{eq:X-prime}
    X'(t)
    =
    \sum_{i=1}^N
    \int_{\mathbb R^N}
    \bigl(u_1^{m_i}-u_2^{m_i}\bigr)
    \partial_{x_ix_i}\phi\,dx
\end{equation}
for almost every $t\in(0,T)$.

We estimate separately  the fast contributions and the other ones. If
$i\in I_2\cup I_3$, the function $s\mapsto s^{m_i}$ is Lipschitz on
$[0,L]$, then $
    0\leq u_1^{m_i}-u_2^{m_i}
    \leq C_L (u_1-u_2)$
and therefore
\[\left|
    \int_{\mathbb R^N}    \bigl(u_1^{m_i}-u_2^{m_i}\bigr)
\partial_{x_ix_i}(\phi_2\phi_3) \phi_1\,dx
    \right|
    \leq
    \eta C_LX(t).\]

Let now $i\in I_1$. Since $0<m_i<1$, concavity gives
\begin{equation}\label{Cond1}
    0\leq u_1^{m_i}-u_2^{m_i}
    \leq (u_1-u_2)^{m_i}.
\end{equation}
Using H\"older's inequality, we obtain \begin{equation}\label{Cond2}
\begin{aligned}
    \left|
    \int_{\mathbb R^N}
\bigl(u_1^{m_i}-u_2^{m_i}\bigr)
\partial_{ii}\phi\,dx
    \right|
    &\leq
    \int_{\mathbb R^N}
    (u_1-u_2)^{m_i}
|\partial_{x_ix_i}\phi_1|
\phi_2\phi_3\,dx
    \leq X(t)^{m_i}Y_i^{1-m_i},
\end{aligned}
\end{equation}
where
\[Y_i=\int_{\mathbb R^N}
    \left|
        \phi_1^{-m_i}\partial_{x_ix_i}\phi_1
    \right|^{1/(1-m_i)}
\phi_2\phi_3\,dx.
\]
A direct change of variables gives
\[
\begin{aligned}
Y_i&=C_i\left(\int_{\mathbb R^{N_2}}\phi_2 \right)\left(\int_{\mathbb R^{N_3}}\phi_3\right)\left(\prod_{j\in I_1}L_j\right)
    L_i^{-2/(1-m_i)}
    =
    C_i
    \left(
    \int_{\mathbb R^{N_2}}\phi_2\right)\left(\int_{\mathbb R^{N_3}}\phi_3
    \right)
    \Lambda^{-\mu},
\end{aligned}
\]
where $
    \mu
    =
    1-\frac12\sum_{j\in I_1}(1-m_j)>0$
by assumption \eqref{H2 bis}.

Once the scales $A_i$ have been fixed, the integrals of
$\phi_2$ and $\phi_3$ appearing in $Y_i$ are finite constants
independent of $\Lambda$.  Young's inequality yields
\begin{equation}
\label{Cond3}
X(t)^{m_i}Y_i^{1-m_i}
    \leq
    \eta X(t)
    +
    C(m_i)\eta^{-m_i/(1-m_i)}Y_i.
\end{equation}
Since $\mu>0$, we can now choose $\Lambda$ sufficiently large that
\begin{equation}\label{Cond4}
     \sum_{i\in I_1}
    C(m_i)\eta^{-m_i/(1-m_i)}Y_i
    \leq\eta.
\end{equation}
Combining estimates \eqref{Cond1}-\eqref{Cond4} with \eqref{eq:X-prime}, we obtain
\begin{equation}\label{eq:X-absolute}
    |X'(t)|
    \leq
    \eta C_0X(t)+\eta,
\end{equation}
where $
    C_0=1+N_1+C_L$ 
is independent of all cutoff scales. Integrating both sides of \eqref{eq:X-absolute} gives
\begin{equation}
    \label{stima diff}
    e^{-\eta C_0t}X(0)
    -
    \frac{1-e^{-\eta C_0t}}{C_0}
    \leq
    X(t)
    \leq
    e^{\eta C_0t}X(0)
    +
    \frac{e^{\eta C_0t}-1}{C_0}.
\end{equation}

 Let
$\eta_k\downarrow0$. For every $k$, first choose
$A_{i,k}$, $i\in I_2\cup I_3$, so that
\[
    A_{i,k}\geq k,
    \qquad
    \frac{C}{A_{i,k}^2}\leq\eta_k.
\]
After $ A_{i,k}$ have been fixed, choose
$\Lambda_k\geq k$ sufficiently large that choose $\Lambda_k\geq k$
sufficiently large that
\[ \sum_{i\in I_1}
    C(m_i)\eta_k^{-m_i/(1-m_i)}Y_{i,k}
    \leq\eta_k,\]
and set $
L_{j,k}=\Lambda_k^{(1-m_j)/2}$ for $ j\in I_1.$
Let $\phi_{k}$ be the resulting test function and nd set
\[ X_k(t)
    =
    \int_{\mathbb R^N}
    \bigl(u_1(x,t)-u_2(x,t)\bigr)\phi_k(x)\,dx.
\] Then $0\leq\phi_{k}\leq1$  and $\phi_{k}(x)\longrightarrow1$ 
for every $x\in\mathbb R^N$. Since $u_1(\cdot,0)-u_2(\cdot,0),u_1(\cdot,t)-u_2(\cdot,t)\in L^1(\mathbb R^N)$, dominated
convergence gives
\[
\lim_{k\to\infty}X_{k}(0)
    =
    \int_{\mathbb R^N}(u_1(x,0)-u_2(x,0))\,dx=M_0
\]
and
\[  \lim_{k\to\infty}X_{k}(t)
    =
    \int_{\mathbb R^N}(u_1(x,t)-u_2(x,t))\,dx.
\]
Applying \eqref{stima diff} to $X_k$ with $\eta=\eta_k$, we have
\[
\begin{aligned}
    e^{-\eta_kC_0t}X_k(0)
    -
    \frac{1-e^{-\eta_kC_0t}}{C_0}
    \leq X_k(t)
    \leq e^{\eta_kC_0t}X_k(0)+\frac{e^{\eta_kC_0t}-1}{C_0}.
\end{aligned}
\]
Since $\eta_k\to0$ and $X_k(0)\to M_0$, both the lower and upper
bounds converge to $M_0$. Consequently,
\[
    \int_{\mathbb R^N}
    \bigl(u_1(x,t)-u_2(x,t)\bigr)\,dx
    =
    M_0
    =
    \int_{\mathbb R^N}
    \bigl(u_1(x,0)-u_2(x,0)\bigr)\,dx,
\]
which proves \eqref{masscons}.
\end{proof}
\nc


\subsection{ More properties of the constructed solutions }\label{sec 2nd constr}

Now we recall some properties of solutions constructed in the previous subsection  (by upper or lower approximation\nc ) under our assumptions \eqref{H1}, \eqref{H2 bis} and \eqref{H3}.

\subsubsection{ Monotonicity}
Let us first state  the property the monotonicity of $L^p$ norm. Its proof is standard (see details in \cite{FVV23}).  

\begin{proposition}\label{decay of the $L^p$}
Let $u$ be the constructed solution to \eqref{APM}-\eqref{IC} with $u_0\in L^{1}(\mathbb{R}^N)\cap L^\infty(\mathbb{R}^N)$. Then, $u(t)\in L^{p}(\mathbb{\R^{N}})$ for all $p\in[1,\infty]$ and
\begin{equation}
\|u(t)\|_{p}\leq \|u_{0}\|_{p}.\label{boundLpnormindata}
\end{equation}
\end{proposition}

The conservation of the mass (case $p=1$) is guaranteed by Corollary \ref{P cons massa}.


\medskip

\subsubsection{$L^1$-$L^\infty$ smoothing effect}
Finally, we state the $L^1$ to $L^\infty$ smoothing effect.

\begin{theorem}\label{L1LI} If $u_0\in L^1(\mathbb{R}^N)\cap L^\infty(\mathbb{R}^N)$, then the constructed solution $u$ to \eqref{APM}-\eqref{IC} satisfies
 \begin{equation}\label{Linfty-L1}
 \|u(t)\|_\infty\leq C_{\violet s\nc} t^{-\alpha}\|u_0\|_1^{2\alpha/N}\quad \forall t>0,
 \end{equation}
where the exponent $\alpha$ is defined in \eqref{alfa} and $C_{\violet s\nc}=C(N,m_1,...,m_N)$.
 \end{theorem}

The proof follows from the argument in the Appendix of \cite{FVV23} for the fast diffusion case.

\subsubsection{$L^1$ contraction property}

The next result shows that the constructed solutions enjoy the property of $L^1$ contraction in time in the strong form proposed by B\'enilan \cite{Benilan72} as $T$-contraction, a property that implies comparison.

\begin{theorem}\label{contraction}
For every two constructed  solutions $u_1$ and $u_2$ to \eqref{APM} with respective initial data $u_{0,1}$ and $u_{0,2}$ in $L^{1}(\R^{N})\cap L^\infty(\R^{N})$ we have
\begin{equation}\label{L1_contr}
\int_{\R^{N}} (u_1(t)-u_2(t))_+\,dx\le \int_{\R^{N}} (u_{0,1}-u_{0,2})_+\,dx\,.
\end{equation}
In particular, if $u_{0,1}\le u_{0,2}$ for a.e.  $x$, then for every $t>0$ we have $u_1(t)\le u_2(t)$ for all $x\in \R^N$ and $t>0$.
\end{theorem}

\begin{proof}
 Recalling the approximation procedure of Section \ref{ssec.approx} by Lemma  \ref{L1 contraction per approssimate Rn} the result holds for the solutions of the approximated problems ($P_{n,\varepsilon}$). It is easy to justify that we can pass to the limit first in $n \to\infty$ and then in $\ve\to 0$ to get the same result
 \eqref{L1_contr} for the constructed solutions in $\R^N$.
 \end{proof}

A similar result holds for solutions defined in a bounded or unbounded domain $\Omega$ with smooth boundary using Lemma  \ref{L1 contraction per approssimate}.

\begin{lemma}\label{comparisboundedunbound} Suppose that $u_1$ and $u_2$ are nonnegative solutions to \eqref{APM} defined in a bounded {or unbounded} spatial domain $\Omega$, with smooth boundary, living for a time interval $0\le t\le T$  and suppose that $u_{1}\le u_{2}$ on $\partial   \Omega$. Then the contraction result holds. If  we have \, $\int_{\Omega} (u_{0,1}-u_{0,2})_+\,dx=\infty$ there is no assertion.
\end{lemma}

\subsubsection{ Finite propagation in the slow diffusion  directions}
Now we prove the following proposition on the control of the support of solutions with a  nonnegative  bounded and compactly supported initial datum. We consider the  mixed case where there is a number $N_3>0$ of slow directions. The control is obtained only in those slow directions. As we saw in the previous paper \cite{FVV23} the case were we have only fast directions leads to solutions that are everywhere positive  (infinite propagation).

\begin{proposition}\label{Lemma cont supp}
Let there be $N_3 >0$ slow directions\nc. Let $u$ be a constructed solution of the Cauchy problem \eqref{APM}-\eqref{IC} with a nonnegative  bounded and compactly supported initial datum $u_0$, i.e. $u_0\leq L$ and $u_0(x)=0$ for $x$ outside the box $D_R:=\{x:|x_i|<R\quad \forall i\}$. For all $t>0$ there exist $R_i(t)\geq R$ such that $u(x,t)=0$ for $x$ outside the strip
$$
S_{R(t)}:=\{x: |x_i|<R_i(t) \ \hbox{ for any \  }i\in I_3\}
$$
for any $t>0$.
\end{proposition}

\noindent{\bf Remark.} We find bounds $R_j(t)$ for the propagation spread of the solution in any slow direction $x_j$; these bounds grow like a linear function in time with any constant velocity $0<A<1$, see formula \eqref{K}.  We concentrate below in super solutions moving to the right. Applying the reflected argument to the negative half-space, we can obtain the asserted result that bounds the support of the solution on a two-sided strip.

\begin{proof}
 For $\varepsilon>0$ and  $n\in\mathbb{N}$ and let $D_n:=\{x:|x_i|<n \quad\forall i\}$. Let $u_{n,\varepsilon}$ be the solution of problem \eqref{PCD appr}.
 Fix $j\in I_3$ such that $m_j>1$. Let us work in the half-space $H_j=\{x:x_{j}>R\}$ and let
\begin{equation}
 \overline{u}(x,t)=\left[ cA(At+ K_j\nc-x_j)\right]^{\frac{1}{m_j-1}}_+
\end{equation}
 be a super-solution of \eqref{APM} of the one-dimensional traveling type, \cite{Vlibro}. We take a  constant $c=c(m_{j})$ such that $c\leq\frac{m_{j}-1}{m_{j}}$, a fixed constant $A<1$ and a constant $K=K_j>0$ that will be appropriately chosen.

Let $\varsigma>0$. By the analysis of Proposition 4.1 in \cite{Vlibro} there exists a monotone decreasing sequence  $\overline{u}_\varsigma $ of the traveling type such that $\overline{u}_\varsigma$ is a super-solution of the PME in that direction $x_{j}$, $\overline{u}_\varsigma\geq\varsigma$ and $\overline{u}_\varsigma\rightarrow \overline{u}$ as $\varsigma\rightarrow0$ ({we  also have $\overline{u}_{\varsigma}-\overline{u}\geq \varsigma$}).

We want to apply Lemma \ref{L1 contraction per approssimate} in $D_n\cap H_j$. Recall that the initial datum $u_0$ is zero in $H_j$, then ${u_0}_{n,\varepsilon}(x,0)=\varepsilon\leq\overline{u}_\varsigma(x,0)$ in $D_n\cap H_j$ for $\varsigma \geq\varepsilon$.
Moreover, since $u_0\leq L$ by hypothesis, we know by Proposition \ref{decay of the $L^p$} that $u(x,t)\leq L$ for all $x$ and $t$ and in particular $u(x,t)\leq L$ on the lateral boundary of $H_j$ for all $t>0$. Then, in order to have  $\overline{u}(x,t)\geq L$ on the set $x_{j}=R$ we choose $K_j$ large enough
\begin{equation}\label{K}
K_j= R + c^{-1}A^{-1}L^{m_{j}-1}.
\end{equation}
Then $u_{n,\varepsilon}(x,t)\leq  L+\varepsilon \leq \overline{u}(x,t)+\varepsilon \leq\overline{u}_\varsigma(x,t)$ on the set $x_j=R$ for $t>0$ if $\varepsilon$ is small enough.  Finally, $u_n(x,t)=\varepsilon\leq \varsigma \leq\overline{u}_\varsigma(x,t)$ on the other part of the boundary of $D_n\cap H_j$ for $t>0$ when $\varsigma \geq\varepsilon$.
Now we are in position to apply Lemma \ref{L1 contraction per approssimate}, thus  obtaining
$$
u_{n,\varepsilon}(x,t)\le \overline{u}_\varsigma (x,t) \quad \mbox{ for }  x\in D_n\cap H_j, \ t>0
$$
when $\varsigma \geq\varepsilon$ and $\varepsilon$ is small.
By our construction (see Subsection \ref{ssec.approx}) we have $u_{n,\varepsilon}\rightarrow u$ as $n\rightarrow\infty$ and as $\varepsilon\rightarrow0$, then we get
$$
u(x,t)\le \overline{u}_\varsigma(x,t) \quad \mbox{ for } x\in H_j, \ t>0,
$$
and putting $\varsigma\rightarrow0$ we conclude
$$
u(x,t)\le \overline{u}(x,t) \quad \mbox{ for } x\in H_j, \ t>0.
$$
It follows that $ u(x,t)=0$ for $x_j>R_j(t):= K_j+At$ with $K_j $ given by \eqref{K}.

The argument  holds \nc for all $j\in I_3$.
\end{proof}

\begin{remark}\label{Rmk contr supp}

    $\bullet$ Notice that $K_j=K_j(A)$ depends on $A$ and increases as
$A\downarrow0$. Thus, although the slope of the resulting support
bound is $A$, the estimate is not uniform as $A\to0$.\nc

 $\bullet$  The previous proposition works if $u_0(x)=0$ for $x$ outside the strip $S_R:=\{x:|x_i|<R\quad \forall i\in I_3\}$.

\end{remark}

\subsection{Solutions with $L^1$ data}

The existence of solutions for datum $u_0\in L^1(\mathbb{R}^N)$ is based on the idea of approximating the initial
data by a sequence of bounded integrable functions and then passing to the limit in
the approximate problems. The techniques are rather classical and the key tools needed to pass to the limit are the $L^1$- contraction property and the smoothing effect.  In particular we recall that the analogue of Theorem \ref{P uniq  comp supp} and Corollary
\ref{P cons massa} hold.

The following Theorem summarizes the existence, uniqueness and all the properties satisfied by the constructed solution with $L^{1}$ data.

\begin{theorem}\label{EUWES} Let the exponents $m_i$ satisfy assumptions  \eqref{H1},  \eqref{H3} and  \eqref{H4}. Then, for any nonnegative $u_0 \in L^1(\mathbb{R}^N)$ {there is a unique function $u\in C([0,\infty): L^1(\mathbb{R}^N))$ such that $u, u^{m_{i}}\in L^{1}_{loc}(Q)$ for all $i=1,...,N$, and equation \eqref{APM} holds in the distributional  sense in $Q=\mathbb{R}^N\times(0,+\infty)$, with the following additional properties:}
\begin{itemize}

\item [1)]  $u(x,t) $ is a uniformly bounded function for each $\tau>0$ and \eqref{Linfty-L1} holds.

\item[2)]  Let $Q_{\tau}=\ren\times (\tau,\infty)$. We have $\partial_i u^{m_{i}}\in L^{2}(Q_{\tau})$ for every $i$ and the energy estimates \eqref{Energywholespace bis} are satisfied.
 Equation \eqref{APM} holds in the weak sense of  \eqref{weak.ren} applied in $Q_{\tau}$ for every $\tau>0$.

\item [3)] Consequently, the maps $S_t: u_0\mapsto u(\cdot,t)$ generate a semigroup of $L^1$ ordered contractions in $L^1_+(\ren)$. The $L^1$-contraction estimates \eqref{L1_contr} are satisfied. The maximum principle applies.

\item[4)] Conservation of mass holds: for all $t>0$ we have \ $\int_{\ren} u(x,t)\,dx=\int_{\ren} u_0(x)\,dx$.

\item [5)] If we start with initial data $u_0\in L^1(\ren)\cap L^\infty(\ren)$ we may also conclude item 2) with $\tau=0$ and $u(x,t)$ is uniformly bounded and continuous in space and time in $\mathbb{R}^N\times(0,\infty)$. 
\end{itemize}
\end{theorem}
  \begin{proof}
 Assume that $u_{0}\in C_{0}^{\infty}(\R^{N})$. By \cite[Theorem 1.2 ]{S01bis} in Song's uniqueness paper, we have only one solution for equation \eqref{APM} with initial datum $u_{0}$, which is exactly the one obtained by approximation in Section \ref{ssec.approx}. This implies that for two solutions with smooth initial data, the $L^{1}$ contraction in the form \eqref{L1_contr appr} holds. Moreover, the smoothing effect holds. Now, if $u_{0}\in L^{1}$, we approximate $u_{0}$ by a sequence of smooth compactly supported functions $u_{0n}$ and the corresponding solutions $u_{n}(x,t)$ converges in $C([0,T];L^{1}(\R^{N}))$ by the contraction principle. Moreover, estimates \eqref{Energywholespace bis} give that $u$ is a distributional solution to \eqref{APM} and takes the datum $u_{0}$ in the $L^{1}$ sense (a so called limit solution). Passing to the limit in the smoothing effect, we have that $u$ satisfies it as well. As for the uniqueness, we can follow the comparison principle established in \cite[Theorem 1-1]{JS06} Song's paper for $L^{1}$ regular solution (which is our case, since the limit solutions are continuous by Proposition \ref{prop cont} and bounded away from $t=0$ by the smoothing effect). In conclusion, there exists a unique solution $u$ verifying 1)-2)-4). Finally, since the unique $L^{1}$ regular solution is the limit solution, also the $L^{1}$ contraction \eqref{L1_contr}  holds. The continuity is a consequence of the next Proposition \ref{prop cont}.
 \end{proof}

\medskip
The next proposition guarantees the continuity of the solutions.

\begin{proposition}\label{prop cont}
 Under assumptions \eqref{H1}, \eqref{H3} and \eqref{H4}, the solution $u(x,t)$ of \eqref{APM} is continuous in space and time on $\mathbb R^N\times(0,\infty)$.
\end{proposition}

By \cite{BS19} we known that the solution of our equation is locally continuous on $\Omega\times[0,T]$ for every bounded $\Omega\subset\mathbb R^N$ and every $T>0$. Take any point $(x_0,t_0)\in\mathbb R^N\times(0,\infty)$. Choose a bounded neighborhood $\Omega$ of $x_0$ and $T>t_0$. Then $(x_0,t_0)\in\Omega\times[0,T]$,  so the solution $u$ is continuous at $(x_0,t_0)$.

\medskip

 Finally we recall a very useful monotonicity property of the solutions, introduced in \cite{FVV23}. We say that a function $g:\mathbb{R}^N\rightarrow\mathbb{R}$ is \ SSNI if it is a  symmetric function in each variable $x_i$ and a nonincreasing function in $|x_i|$ for all $i$,\textit{ i.e.}
\begin{equation}\label{simm}
 g(x_1,\cdots,x_N)=g(|x_1|,\cdots,|x_N|) \quad \forall x \in \mathbb{R}^N,
\end{equation}
and for all $j=1,\cdots,N$
\begin{equation}\label{mon}
g(|x_1|,\cdots,|x_j| ,\cdots,|x_N|)\leq g(|x_1|,\cdots,|\widehat{x}_j| ,\cdots,|x_N|) \quad \text{ if }|\widehat{x}_j|\leq |x_j|.
\end{equation}
We say that the evolution function $u(x,t)$ is  \ SSNI if it is an \ SSNI function with respect to the space variable for all $t>0$.
The next result states the conservation in time of the SSNI property.

\begin{proposition}\label{Prop 3}
Let $u$ be a  nonnegative solution of the Cauchy problem \eqref{APM}-\eqref{IC} with a nonnegative
initial datum $u_0\in L^1(\mathbb{R}^N)$. If $u_0$ is  SSNI function,
then so is $u(\cdot,t)$
for all fixed $t>0$.
\end{proposition}

 The proof is contained in papers \cite{FVV23} and \cite{FVV25}.


\section{Existence and uniqueness of the self-similar fundamental solution}\label{sec.exfs}
The main result of this Section, which is one of the  principal \nc results of the paper, regards the existence and uniqueness of self-similar fundamental solution with finite mass under assumptions \eqref{H1},  \eqref{H3} and \eqref{H4}. As we will see, for the existence part there is a substantial difference in the fixed point argument used in the proof in  \cite{FVV23} and in \cite{FVV25}.

\begin{theorem}\label{fundamental solution} Under the restrictions \eqref{H1}, \eqref{H3} and \eqref{H4}, for any mass $M>0$ there is a unique self-similar fundamental solution $U_M(x,t)\ge 0$ of equation \eqref{APM} with mass $M$ obtained as limit of approximate nonnegative integrable solutions. The profile $F_M$  of such a solution is an SSNI (separately symmetric and non-increasing) function such that $F_M(y)\leq  G_{M_0} \nc(y)$ for a suitable choice of the $L^1$-barrier  $ G_{M_0}$ given by \eqref{G_k bis}. $F_M$ is zero outside $S_R=\{x:|x_i|<R\, \ \forall i\in I_3\}$ with some $R>0$. Moreover the set $\Omega (F_M)=\{y: F_M(y)>0\}$ is open and star-shaped around the origin and $F_M$ is $C^\infty$ smooth inside $\Omega (F_M)$ and continuous in $\ren$.
\end{theorem}


The proof of the \bf uniqueness \rm of the  self-similar fundamental  solutions  stated in Theorem \ref{fundamental solution} combines a number of different arguments that we have already established in the fast diffusion paper \cite{FVV23}, also in the fractional $p$-Laplacian \cite{VazFPL1-2020, VazFPL2-2021}. Even is they are delicate, we think they need not be repeated here.
Indeed, the SSNI property  of the self-similar solutions can be proved as in \cite[Lemma 6.2]{FVV21}. The star-shaped property  of the set of positivity of profiles $F_M$ follows as in \cite[Lemma 6.3]{FVV21}. Observe that by Proposition \ref{prop cont}, the stationary profile $F_{M}$ is continuous\nc. Finally we refer to \cite[Subsection 6.1]{FVV23} for the mass-difference analysis that yields the uniqueness result.

\medskip

We will devote more attention to the proof of  \bf existence\rm. It  will  divided into several subsections containing steps that contribute needed results. We point out that the control of  profile  $F_{ M\nc}$  by the barrier $  G_{M_0} \nc$  defined by \eqref{G_k bis} \nc gives the following upper bound for each fast direction  $i\in I_1$:
\begin{equation}
F_{  M }(y)\leq O(|y_i|^{-q_i})
\end{equation}
for all exponents $0<q_i<2/(1-m_i)$ in the direction of $i$-axis as $y_i$ is big enough.

\subsection{An upper barrier for the rescaled flow}\label{sec.upper}%

The construction of an upper barrier in an outer domain will play a key role in the proof of existence of the  self-similar fundamental solution.

We first observe that our assumption (H2) guarantees that
\begin{equation}\label{33}
\frac{1}{\sigma_i}<\frac{2}{1-m_i} \quad \hbox{ if } m_i<1
\end{equation}

\begin{proposition}\label{P1}
Let us assume  \eqref{H1}, \eqref{H2} and \eqref{H3}\nc. Let $\delta>0$ and $\theta_i\geq 2$ such that
\begin{equation}\label{delta bis}
\frac1{\sigma_i}<\delta\theta_i<\frac2{1-m_i}\quad \hbox{ if } m_i<1
\end{equation}
\begin{equation}\label{delta bis2}
\frac1{\sigma_i}<\delta\theta_i \quad\hbox{ if } m_i\geq1.
\end{equation}

Let $\Omega_r=\{y\in \mathbb{R}^N: \ \sum_{i=1}^N|y_i|^{\theta_i}\ge r\}$ be an anisotropic outer domain, where
$r>0$ is given by
\begin{equation}\label{r}
r:=\max_i\left(\frac{N\delta m_i(\delta m_i+1)\theta_i^2}{(\delta\min_i\{\sigma_i\theta_i\}-1)\alpha}\right)^{\frac{1}{2/\theta_i-\delta(1- m_i)}}.
\end{equation}
Then the function
\begin{equation}\label{outer.barr}
\overline{F}(y)=\left( \sum_{i=1}^N |y_i|^{\theta_i} \right)^{-\delta}
\end{equation}
is a supersolution to equation \eqref{StatEq} in the domain $\Omega_r$ and  $\overline{F}\in L^1(\Omega_r)$.
\end{proposition}

We say that $\overline{F}$ is a weak (energy) supersolution to \eqref{StatEq} in ${\mathbb{R}^N\setminus B_R(0)}$ if $\overline{F}\in L^2 (\mathbb{R}^N\setminus B_R(0))$,
$(\overline{F}^{m_{i}})_{y_{i}}\in L^2(\mathbb{R}^N\setminus B_R(0))$ for all $i=1,...,N$ and the following inequality holds
\[
\sum_{i=1}^{N}\int_{\mathbb{R}^N\setminus B_R(0)}\left[(\overline{F}^{m_i})_{y_i}\varphi_{y_{i}}+\alpha \sigma_{i}  y_{i} \overline{F}\, \varphi_{y_i}\right]dy\geq 0
\]
for all the nonnegative functions $\varphi\in C_{c}(\mathbb{R}^N\setminus B_R(0))$.  A classical supersolution occurs when
$$
\sum_{i=1}^{N}\left[(F^{m_i})_{y_iy_i}+\alpha \sigma_i\left( y_i F\right)_{y_i}
\right] \le 0
$$
everywhere in the chosen domain. The opposite sings apply to subsolutions. Similar definitions hold   for the parabolic problem.

In the choice of exponents for the supersolution we can take $\theta_i\delta$ as close as we want to the dimensional exponent $2/(1-m_i)$ in the directions where $m_i<1$.

For the proof of Proposition \ref{P1} we refer to Proposition 10.1 of \cite{FVV23}. We have only to observe that $\delta-\delta m_i-2/\theta_i$ is negative for $i$ such that $m_1\geq1$ and it becomes negative for $i$ such that $m_i<1$  using \eqref{delta bis}. Finally, we observe that $\overline{F}$ is an SSNI function. \nc


\medskip

Completing $\overline{F}$ inside the inner domain $\ren\setminus \Omega_r$ by the constant $\max_{y\in \Omega_r}\overline{F}(y)$ we obtain the global function (see Fig. \eqref{fig:boat2})
$$
G=\min\,\{\overline{F}(y),\max_{y\in \Omega_r}\overline{F}(y)\} \in L^1(\ren)
$$
We set as barrier a suitable rescaled (according to formula
\eqref{Tk}) $\mathcal{T}_k\overline{F}(y)$ of $\overline{F}(y)$, the function given in \eqref{outer.barr} defined in the exterior domain $\Omega_r$, defined in Proposition \ref{P1} .
We stress that in \eqref{Tk} we take $\nu_i=(m_i-1)/2$ and then $\nu_i$ are positive or negative or zero depending on $m_i$. In this way the inner hole $ K_r  =\ren\setminus \Omega_r$ changes into
$$
{\mathcal T}_k  K_r=\{y=(y_1,\cdots,y_N)\in \mathbb{R}^N: \ \sum_{i=1}^N(k^{-\nu_i}\violet |y_i|\nc )^{\theta_i}< r\}.
$$
Then in the direction $i\in I_1$ it becomes small (resp. large) as we want if $k$ is large (resp. small). Otherwise, in the direction $i\in I_3$ it becomes small (resp. big) as we want if $k$ is small (resp. big). Finally, it doesn't change in the direction $i\in I_2$. Note that this operation changes the mass ({or the $L^1$ norm)
\begin{equation}\label{Change mass bis}
\int_{\mathcal{T}_k\Omega_{r}} F_k(y)dy= k\int_{\mathcal{T}_k\Omega_{r}} F(y_i\,k^{-\nu_i})\,dy=k^{\beta} \,\int_{\Omega_r} F(z)\,dz\,,
\end{equation}
where $\beta=1+\sum_i\nu_i=1+N(\overline {m}-1)/2>0$ and we denote the rescaled set of $\Omega_r$ by
\begin{equation}\label{Tk Omega bis}
\mathcal{T}_k\Omega_r=\left\{y \in\mathbb{R}^N:(k^{-\nu_1}y_1,\cdots,k^{-\nu_N}y_N )\in \Omega_r \right\}=\{y\in \mathbb{R}^N: \ \sum_{i=1}^N |k^{-\nu_i}y_i|^{\theta_i}\ge r\}.
\end{equation}
A family of barrier functions is
\begin{equation}\label{G_k tris}
G_{k}(y)=\min\{
\mathcal{T}_{k}\overline{F}(y),
\max_{\mathcal{T}_{k}(\Omega_r)}\mathcal{T}_{k}\overline{F}(y)\}
\end{equation}
for every $k>0$, where $\mathcal{T}_k$ is defined in \eqref{Tk} and $\overline{F}$ is given in \eqref{outer.barr}. This family of barriers can be rewritten in terms of the mass $M$:
\begin{equation}\label{G_k bis}
G_{M}(y)=G_k(y)\quad \hbox{if } \int_{\mathbb{R}^N} G_k(y) \, dy =M.
\end{equation}
\medskip

The following comparison result is stated in terms of the solutions $v$ of the rescaled equation \eqref{APMs}. We recall that the relation between $u$ and $v$ is given by \eqref{NewVariables} and the equation is invariant under time shift $t_0$. We also recall that $\tau_0=\log t_0$  (for every $t_0\violet>0\nc$ \violet and $\tau_0=-\infty$ for $t_0=0$\nc) is the initial time for the Cauchy problem for \eqref{APMs}, \textit{i.e.} $v(y,\tau_0)=v_0(y)$.

\begin{theorem}[Barrier comparison]\label{thm.barr}  Let us assume that \eqref{H1}, \eqref{H3} and \eqref{H4} hold. Let $v$ be a solution of \eqref{APMs} with a nonnegative initial datum $v(y,\tau_0)=v_0(y)\in L^1(\mathbb{R}^N)\cap L^\infty(\mathbb{R}^N)$ such that
\begin{itemize}
\item[(i)] $v_0(y)\leq L$ a.e. in $\mathbb{R}^N$
\item[(ii)]$\int v_0(y) \,dy\leq M$,
\end{itemize}
where  $M>0$ and $L>0$. Then there exists $M_0$   large enough such that
$$
v_0(y)\leq G_{M_0}(y) \qquad \mbox{ a.e in } \mathbb{R}^N
$$
implies
\begin{equation}\label{outer.comp}
v(y,\tau)\le G_{M_0}(y)  \quad \mbox{ for } \ y\in \ren, \ \tau>\tau_0,
\end{equation}
\end{theorem}

\begin{figure}[t!]
 \centering
 \vspace{-3.0cm}
\includegraphics[scale=1.3]{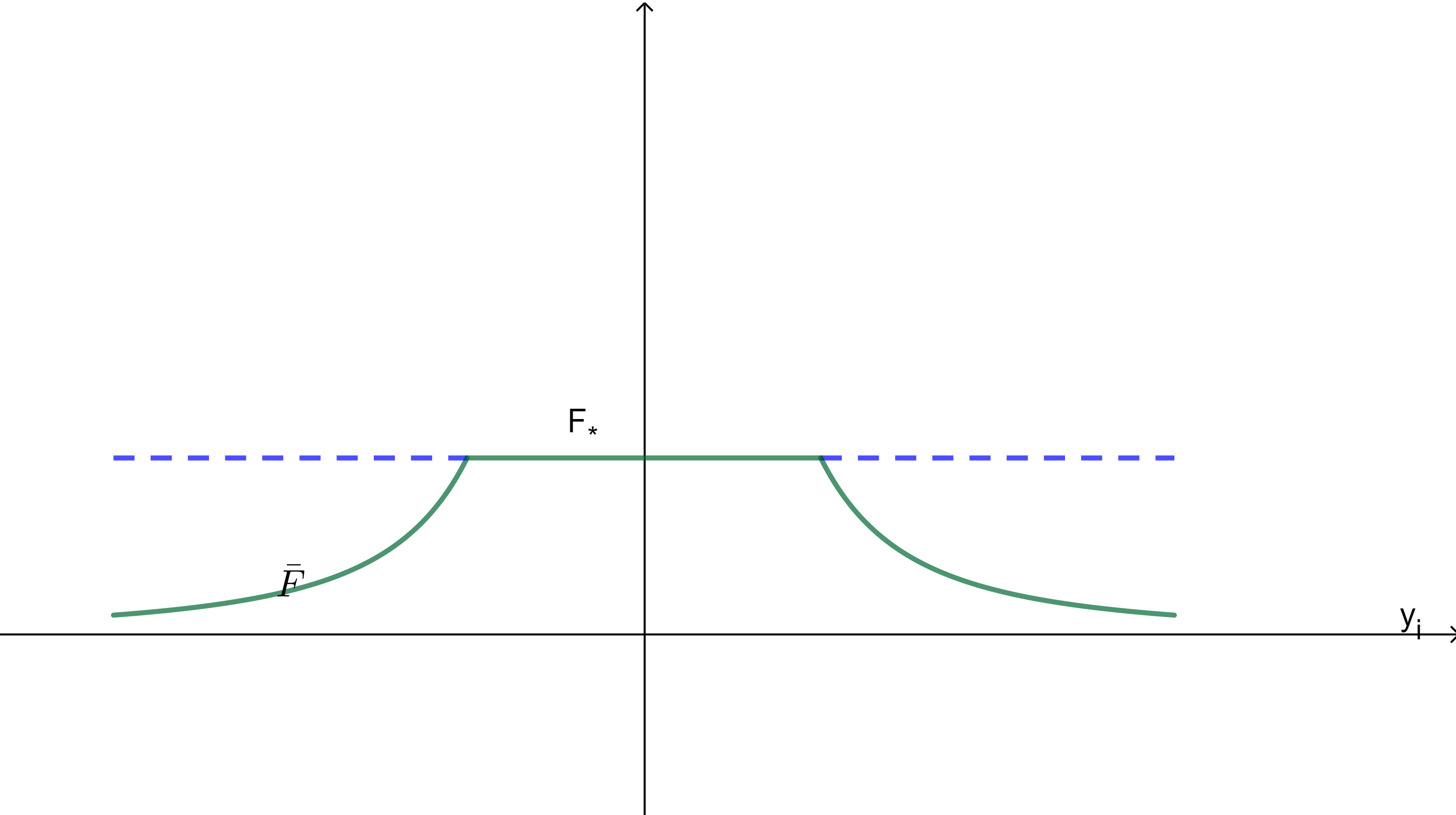}
 \caption{The barrier for $y_j=0,\forall j\neq i$ and $k=1$}
  \label{fig:boat2}
\end{figure}

The proof of the previous Theorem  follows the main ideas of the proof of Theorem 3.1 in \cite{FVV23}. However, for the reader’s convenience, we provide a more detailed proof below.

\begin{proof}
The proof is divided in two steps.\\[0.5pt]
$\bullet$ {\textit{Global estimate of $v$.}
This is the easy part. By time translation in the rescaled equation take $\tau_{0}=0$ and use $t_{0} = 1$. Let $C_s$ be the constant in \eqref{Linfty-L1} and set
\[
B_{\ast} =2^{\alpha}\max\left\{L,C_sM^{2\alpha/N}\right\}.
\]
Then we have
\[
v(y,\tau)=(1+t)^{\alpha}u(x,t)\leq B_{\ast},
\]
for all $\tau\geq0$. Indeed, if $t<1$ we have
\[
v(y,\tau)\leq 2^{\alpha}u\leq 2^{\alpha}L
\]
whilst fot $t>1$
\[
v(y,\tau)\leq C_{s}\left(\frac{1+t}{t}\right)^{\alpha}M^{2\alpha/N}\leq 2^{\alpha}C_{s}M^{2\alpha/N}.
\]

\noindent $\bullet$ \textit{Comparison argument in the exterior region.}
Let
\[
W(x,t)
=
(1+t)^{-\alpha}
G_k\left(
(1+t)^{-\alpha\sigma_1}x_1,\ldots,
(1+t)^{-\alpha\sigma_N}x_N
\right),
\]
and consider the time-dependent exterior domain
\[
\Omega(t)
=
\left\{
x\in\mathbb R^N:
\sum_{i=1}^N
k^{-\violet \theta_i\nc \nu_i}(1+t)^{-\alpha\sigma_i\theta_i}
|x_i|^{\theta_i}>r
\right\}.
\]
We will fix the constant $k$ later.
By Proposition \ref{P1} and the scaling identities \eqref{NewVariables},
$W$ is a supersolution of \eqref{APM}
in the space-time region $
\{(x,t):x\in\Omega(t),\ t>0\}$.
We now apply the comparison principle in
time-dependent domains. For every $n\in\mathbb N$
and $T>0$, define
\[
E_n(t)=D_n\cap\Omega(t),
\qquad 0\leq t\leq T,
\]
and
\[
\Sigma_{n,T}
=
\{(x,t):x\in E_n(t),\ 0<t<T\}.
\]
Since $E_n(t)\subset D_n$ for all $t$,
the family $\{E_n(t)\}_{t\in[0,T]}$
is uniformly bounded. Moreover, its boundary
is Lipschitz, with a fixed portion inherited
from $\partial D_n$ and a moving portion
inherited from $\partial\Omega(t)$.}

Let $u_n$ be the sequence of energy solutions to the Cauchy-Dirichlet problem associated to \eqref{APM} in $D_n$, with zero boundary data on $\partial D_{n}$ and $t>0$ and initial data $u^0_{n}(x)$, which is a sequence of nonnegative smooth functions such that $u_n^0\leq u_0$ converging to $u_{0}$.
Notice that $W$ is a nonnegative supersolution
in $\Sigma_{n,T}$.
We verify the ordering on the parabolic
boundary of $\Sigma_{n,T}$.
First, at $t=0$, the initial ordering
and the choice of the barrier give
\begin{equation}\label{initialorder}
u_n(x,0)\leq W(x,0)
\qquad\text{for }x\in E_n(0).
\end{equation}
Next, on the fixed part of the lateral
boundary, $
\partial D_n\cap\overline{\Omega(t)}$,
the homogeneous Dirichlet condition yields
\[
u_n(x,t)=0< W(x,t).
\]
Finally, on the moving part of the lateral
boundary $
D_n\cap\partial\Omega(t)$,
we use the global estimate for $u$ (the limit of $u_n$) and the
ordering $u_n\leq u$.
We have
\[
u_n(x,t)
\leq u(x,t)
\leq (1+t)^{-\alpha}B_*.
\]
On $\partial\Omega(t)$, the self-similar
variables belong to the boundary of
$\mathcal T_k\Omega_r$, where the barrier
takes its constant truncation value
$
C_k=
\max_{\mathcal T_k\Omega_r}
\mathcal T_k\overline F$.
Choosing $k$ sufficiently large so that
$C_k> B_*$, we obtain
\[
W(x,t)
=
(1+t)^{-\alpha}C_k
> (1+ t )^{-\alpha}B_*.
\]
Consequently,
\[
u_n(x,t)< W(x,t)
\qquad
\text{for }x\in D_n\cap\partial\Omega(t).
\]
In conclusion we find
\[
u_n(x,t)< W(x,t)\quad \text{ on }
\Gamma_{n,T}:\left\{(x,t)\in \Sigma_{n,T}:\,x\in \partial E_{n}(t),\,t\in [0,T]\right\}.
\]
By the uniform continuity of $u_{n}$ and $W$ on $\Gamma_{n,T}$ and the above positivity, we can find a neighborhood of $\Gamma_{n,T}$ on which
\[
u_{n}<W.
\]
Now we set, for all $i=1,...,N$
\[
w=(u_{n}-W)_{+},\quad \rho_{i}=(u_{n}^{m_{i}}-W^{m_{i}})_{+}.
\]
Then from the previous positivity property we have that
\[
w=0,\quad \rho_{i}=0 \quad \text{ close to }\Gamma_{n,T}.
\]
Also observe that $w$ and $\rho_{i}$ have the same positivity set. Now we define
\[
K_{n,T}=
\overline{\left\{(x,t)\in \Sigma_{n,T}:\,w(x,t)>0\right\}}.
\]

Since $w$ vanishes on the parabolic boundary $\Gamma_{n,T}$, we have that $K_{n,T}$ has positive distance from such boundary. Moreover,
\begin{equation}\label{supprhoi}
\text{supp }\rho_{i}\subset K_{n,T}.
\end{equation}
Now we choose a smooth function $\Phi(x,t)$ such that
\begin{equation}\label{firstphi}
0\leq \Phi\leq 1,
\end{equation}
\begin{equation}\label{secondphi}
\Phi=1 \quad\text{in a neighborhood of }K_{n,T}, \quad \Phi=0 \quad\text{in a neighborhood of }\Gamma_{n,T}
\end{equation}
The distributional Kato inequality and the fact that $u_{n}$ is a solution and $W$ is a supersolution
give
\begin{equation}\label{eq:kato-moving}
\partial_t w
\leq
\sum_{i=1}^N\partial_{x_ix_i}\rho_i
\qquad\text{in }\mathcal D'(\Sigma_{n,T}).
\end{equation}
which in particular entails
\begin{equation}\label{Kato1}
-\int_{\Sigma_{n,T}}w\,\partial_{t}\Psi\,dx\,dt
\leq
\sum_{i=1}^N
\int_{\Sigma_{n,T}}\rho_{i}\Psi_{x_ix_i}\,dx\,dt
\end{equation}
for any test function $\Psi.$ Let us consider a function $\eta\in C_{0}^{\infty}(0,T)$. Plugging $
\Psi(x,t)=\Phi(x,t)\,\eta(t)$ inside \eqref{Kato1}, we have
\begin{align*}
-\int_{0}^{T}\left(\int_{E_{n}(t)}w(x,t)\Phi(x,t)dx\right)\eta^{\prime}(t)dt
&\leq
\int_{0}^{T}\left(\int_{E_{n}(t)}w(x,t)\partial_{t}\Phi(x,t)dx\right)\eta(t)dt\\
&+\sum_{i=1}^N
\int_{0}^{T}\left(\int_{E_{n}(t)}\rho_{i}\Phi_{x_ix_i}\,dx\right)\,\eta(t)dt,
\end{align*}
hence
\begin{align*}
\int_{0}^{T}\frac{d}{dt}\left(\int_{E_{n}(t)}w(x,t)\Phi(x,t)dx\right)\eta(t)dt
&\leq
\int_{0}^{T}\left(\int_{E_{n}(t)}w(x,t)\partial_{t}\Phi(x,t)dx\right)\eta(t)dt\\
&+\sum_{i=1}^N
\int_{0}^{T}\left(\int_{E_{n}(t)}\rho_{i}\Phi_{x_ix_i}\,dx\right)\,\eta(t)dt.
\end{align*}
Then for any $0<s<t\leq T$, taking a cutoff function $\eta$ in $[0,T]$ which equals 1 in $[s,t]$,
\begin{align}
\int_{E_{n}(t)}w(x,t)\,\Phi(x,t)dx
-\int_{E_{n}(s)}w(x,s)\,\Phi(x,s)dx\nonumber
&\leq
\int_{s}^{t}\int_{E_{n}(\tau)}w(x,\tau)\partial_{\tau}\Phi\,dx\,d\tau
\label{Kato2}\\&+\sum_{i=1}^N
\int_{s}^{t}\int_{E_{n}(\tau)}\rho_{i}(x,\tau)\Phi_{x_ix_i}(x,\tau)\,dx\,d\tau.\nonumber
\end{align}
Using \eqref{supprhoi} and properties \eqref{firstphi}-\eqref{secondphi} we have that
\[
\partial_{\tau}\Phi=\Phi_{x_{i}x_{i}}=0
\]
in the integrals in the right-hand side of the above inequality. In conclusion we have
\[
\int_{E_{n}(t)}w(x,t)\,dx\leq
\int_{E_{n}(s)}w(x,s)\,dx.
\]
Letting $s\downarrow0$ and using the initial trace of $u_n$ and
the initial ordering \eqref{initialorder}, we obtain
\[
\int_{E_n(t)}(u_n-W)_+(x,t)\,dx=0.
\]
Therefore
\[
u_n(x,t)\leq W(x,t)
\qquad\text{in }\Sigma_{n,T}.
\]
{
Since $T>0$ is arbitrary, the comparison
holds for every positive time. Passing
to the limit as $n\to\infty$, using the
convergence of the approximating solutions,
we obtain
\[
u_*(x,t)\leq W(x,t)
\qquad
\text{for }x\in\Omega(t),\ t>0,
\]
where $u_*$ is the limit  taking the limit as  $n\rightarrow+\infty$ we obtain (see notation in Subsection \ref{sec 2nd constr}). By Theorem \ref{P uniq  comp supp} under assumptions \eqref{H2 bis}  we can identify it  with the solution built in Subsection \ref{ssec.approx}, i.e.
\[
u(x,t)\leq W(x,t)
\qquad
\text{for }x\in\Omega(t),\ t>0.
\]}

Returning to the self-similar variables \eqref{NewVariables}
we conclude that
\[
v(y,\tau)\leq G_k(y)
\qquad
\text{for }y\in\mathcal T_k\Omega_r,
\quad \tau\geq0.
\]

$\bullet$ \textit{ Conclusion.}
In the complementary region
$\mathbb R^N\setminus\mathcal T_k\Omega_r$,
the same inequality follows from the
global $L^\infty$ estimate and the choice
of the constant truncation level $C_k$.
Therefore,
\[
v(y,\tau)\leq G_k(y)
\qquad
\text{for all }y\in\mathbb R^N,\quad\tau\geq0,
\]
which completes the comparison argument.
\end{proof}

\subsection{The fixed point argument}\label{sec.fixed point}

Let $S_\tau$  be the semigroup map associated to the rescaled flow \eqref{APMs},   (\textit{i.e.} the $v$ flow, $S_\tau v_0=v(y,\tau)$).
We take $t_0=1$ in \eqref{NewVariables}, then $\tau_0=0$. We consider bounded integrable initial data $\vp\ge 0$ with the following  conditions in terms of constants $M,L,R>0$ to be chosen:

-A1)  $\int_{\mathbb{R}^N} \vp(y)\,dy=M$.

-A2) $0\le \vp(y)\le L\quad a.e.  \quad y\in\mathbb{R}^N$ .

-A3) we have $\vp(y)=0$ a.e. if $y$ does not lie in the strip: $S(R)=\{y: |y_{i}| \le R  \quad \forall i\in I_3\}$.

-A4) $\vp(y)\leq G_{M_0} (y) \quad \mbox{ a.e in } \mathbb{R}^N$  for $M_0$  large enough (depending on $M$ and $L$), where $ G_{M_0} \nc$ is given by  \eqref{G_k tris}.

-A5)  $\vp$ is SSNI.

\medskip

Let us call $\mathcal{K}$ the set of functions that satisfy A1)-A5).  We observe that $\mathcal{K}=\mathcal{K}(M,L,R,\violet M_0\nc)$.

\begin{lemma}\label{Schauderpart1}
Let $M>0$ and $\tau_1>0$.  Under assumptions \eqref{H1},\eqref{H3}
 and \eqref{H4}, the constants $L$, $R$, and $M_0$
can be chosen such that $
    \mathcal K=\mathcal K(M,L,R,M_0)$
is nonempty, closed, and convex in $L^1(\mathbb R^N)$, and $
    S_{\tau_1}\mathcal K\subseteq\mathcal K$.
\end{lemma}

\begin{proof}
(i) Let us fix $M>0$ and $\tau_1>0$. Set $
    t_1=e^{\tau_1}-1$. By \eqref{decay of the $L^p$} we get
    $
\|S_{\tau_1}\varphi\|_{L^\infty(\mathbb R^N)}
    \leq L
$
for every $\varphi\in\mathcal K$ choosing $L$ such that
\begin{equation}\label{eq:choice-L}
    L
    \geq
    C_s
    \left(\frac{1+t_1}{t_1}\right)^\alpha
    M^{2\alpha/N}
\end{equation}
independently of the remaining
parameters, where $C_s$ is the constant in \eqref{Linfty-L1}. Thus condition\/ {\rm A2)} is preserved by the flow at
time $\tau_1$.

Next, recallig the defintion of $G_k$ given by \eqref{G_k tris} we choose $k$ above the barrier threshold corresponding to the
fixed values of $M$ and $L$. Increasing $k$, if necessary, we may
assume that
\begin{equation}\label{eq:choice-k}
    \int_{\mathbb R^N}
    \min\{L,G_k(y)\}\,dy>M.
\end{equation}
This choice is possible because $G_k(y)\longrightarrow+\infty$ as $k\to\infty
$
for every fixed $y\in\mathbb R^N$. We fix this value of $k$ and define
\[
    M_0=\int_{\mathbb R^N}G_k(y)\,dy.
\]
Choose  $R$ sufficiently large that
\begin{equation}\label{eq:choice-R-mass}
    \Gamma_R
    :=
    \int_{S(R)}
    \min\{L,G_k(y)\}\,dy>M,
\end{equation}
where $S(R)=\{y: |y_i|<R \, \,\forall i\in I_3\}$.
\smallskip

(ii) To prove that $\mathcal K$ is nonempty, define
\[
    \varphi_0(y)
    =
    \frac{M}{\Gamma_R}
    \min\{L,G_k(y)\}\,
    \mathbf 1_{S(R)}(y),
\]
where $\mathbf 1_{S(r)}$ is the characteristic function of set $S(R)$.
Using \eqref{eq:choice-R-mass} we have
\[
    0\leq\varphi_0(y)\leq L \quad
\hbox{and }
    \varphi_0(y)\leq G_k(y).
\]
Moreover, $
    \int_{\mathbb R^N}\varphi_0(y)\,dy=M$
and $\varphi_0$ vanishes outside $S(R)$. Since both $G_k$ and
$\mathbf 1_{S(R)}$ are SSNI,
$\varphi_0$ is SSNI. Therefore $
    \varphi_0\in\mathcal K$
and hence $\mathcal K$ is nonempty.

(iii) Now we prove the invariance of $\mathcal K$. The property A2) is guaranteed by the choice \eqref{eq:choice-L}. The conservation of mass is guaranteed by  Corollary \eqref{P cons massa}. Moreover, by Proposition \ref{Prop 3}, if the initial datum is  SSNI, then $v(y,\tau)$ is also SSNI. The property A4) is a consequence of Theorem \ref {thm.barr}. For property A2) see \cite[Proposition 4.2]{FVV25}. Finally, we prove that property  A3) is preserved.

(iv) We go back to the $u$ variable in the time interval $0\le t\le  t_1$ ($t_1$ corresponds to $\tau_1$). Choose any constant $0<A<1$, by Proposition \ref{Lemma cont supp} and Remark \ref{Rmk contr supp} we have that in the direction $e_{j}$ with a fixed $j\in I_3$
$$
u(x,t)=0 \quad \mbox{ if } \ x_{j}\ge R(t):=R+  c^{-1}A^{-1} L^{m_{j}-1}+At\,,
$$
where the value of $R(t)$ is given in the proof of Proposition \ref{Lemma cont supp}.
We translate this in terms of the rescaled variables $v,y,\tau$. We get
$$
v(y,\tau)=0  \quad \mbox{ if } \ y_{j}\ge (R+ c^{ -1 }A^{-1}L^{m_{j}-1}+At)(t+1)^{-\sigma_{j}\alpha}.
$$
We are interested in $t=t_1$ (i.e. $\tau=\tau_1$). For this value of time we get $$
v(y,\tau_1)=0  \quad \mbox{ if } \ y_{j}\ge (R+ c^{ -1 }A^{-1}L^{m_{j}-1}+At_1)(t_1+1)^{-\sigma_{j}\alpha}.
$$
If we choose $R$ large enough to guarantee \eqref{eq:choice-R-mass}
and
$$
(R+ c^{-1}A^{-1}L^{m_{j}-1} +  A  t_1 )\,( t_1+1 )^{-\sigma_{j}\alpha}\le R,
$$
then we get $v(y,\tau_1)=0$ for $y_{j}\ge R$. This holds in all directions $e_j$ with $j\in I_3$.

\smallskip
Finally, it is easy to check that $\mathcal{K}$ is a closed and convex subset of $L^1(\ren)$.
\end{proof}

\nc

\begin{lemma}\label{lemma.precomp} With the fixed parameters of Lemma \ref{Schauderpart1}, under restrictions \eqref{H1}, \eqref{H3} and \eqref{H4}, the set $\mathcal{K}$ is compact in $L^1(\ren)$. As a consequence, the image set \ $Y=S_{\tau_1}(\mathcal {K})$ is compact in $L^1(\ren)$ as well.\nc
\end{lemma}

\begin{proof}
We use then the Fr\'echet-Kolmogorov theorem, that says that a subset $Y\subset L^1(\ren)$ is relatively compact in $L^1(\ren)$ if and only if the following two conditions hold

(FK1) (Equi-continuity in $L^1$ norm)
$$
\displaystyle \lim_{| z | \to 0} \int_{\ren} |f(y)-f (y+z)|\,dy = 0
 $$
 and the limit is uniform on $f\in Y$.

(FK2) (Equi-tightness) We must have
$$
\displaystyle \lim _{r\to \infty }\int _{|x|>r}\left|f(y)\right|\,dy=0
$$
and the limit is uniform  on $f\in Y$.

  The property  (FK2) holds since  the functions in $\mathcal{K}$ have a  uniformly  bounded support in the direction of axes $y_{N_2+1},\cdots,y_N$ and is controlled (as a consequence of property A4) by the $L^1$ function $ G_M \nc(y)$ in the other directions.

For the proof of (FK1) we proceed as it follows. First we need to prove an integral estimate for one variable functions of bounded variations. More specifically, we prove that for any bounded integral real variable $\psi(t)$ on $\R$, which is even and increasing for $t\leq0$ (and thus decreasing for $t\geq0$)
the following inequality holds
\begin{equation}\label{boundedvarineq}
\int_{\R}|\psi(t+h)-\psi(t)|dt\leq 2|h|\|\psi\|_{L^{\infty}}.
\end{equation}
Though such inequality is rather classical, we will give a simple proof here for the sake of completeness. If (for instance) $h>0$, for any $R>0$ we find
\begin{align*}
\int_{-R}^{R}|\psi(t+h)-\psi(t)|dt
&=
\int_{-R}^{-h}(\psi(t+h)-\psi(t))dt+
\int_{-h}^{0}|\psi(t+h)-\psi(t)|dt+\\
&
\int_{0}^{R}(\psi(t)-\psi(t+h))dt
=:I_{1}+I_{2}+I_{3}.
\end{align*}
Now, due to the symmetry and the monotonicity of $\psi$ in the half axes,
\begin{align*}
I_{2}
&\leq \int_{-h}^{0}
[2\psi(0)-\psi(t+h)-\psi(t)]dt
=2h \psi(0)-\int_{0}^{h}\psi(t)dt
-\int_{-h}^{0}\psi(t)dt\\
&=2h \psi(0)-2\int_{0}^{h}\psi(t)dt
\end{align*}
On the other hand, as $h$ is small,
\begin{align*}
I_{1}&=\int_{h-R}^{0}\psi(t)-
\int_{-R}^{-h}\psi(t)dt=
\int_{0}^{R-h}\psi(t)dt-
\int_{h}^{R}\psi(t)dt
\\&
=\int_{0}^{h}\psi(t)dt+
\int_{h}^{R-h}\psi(t)dt-\int_{h}^{R}\psi(t)dt
=\int_{0}^{h}\psi(t)dt-\int_{R-h}^{R}\psi(t)dt.
\end{align*}
Arguing similarly,
\begin{align*}
I_{3}&=\int_{0}^{R}\psi(t)dt-\int_{h}^{R+h}\psi(t)dt
= \int_{0}^{h}\psi(t)dt
+\int_{h}^{R}\psi(t)dt
-\int_{h}^{R+h}\psi(t)dt
\\&=\int_{0}^{h}\psi(t)dt
-\int_{R}^{R+h}\psi(t)dt.
\end{align*}
Therefore
\[
\int_{-R}^{R}|\psi(t+h)-\psi(t)|dt\leq 2h\psi(0)
-\int_{R-h}^{R}\psi(t)dt
-\int_{R}^{R+h}\psi(t)dt
\]
and passing to the limit as $R\rightarrow+\infty$ we find \eqref{boundedvarineq}.

Now let us take any large box $Q_{A}= [-A,A]^N$, $A>1$, $h\in \R$ and using Fubini's theorem write for $f\in \mathcal{K}$ and $i=1,...,N$
\begin{align}\label{FG0}
\int_{Q_{A}}|f(y+he_{i})-f(y)|dy&=
\int_{[-A,A]^{N-1}}dy^{\prime}\int_{-A}^{A}|g_{y^{\prime}}(t+h)-g_{y^{\prime}}(t)|dt,
\\ \nonumber &\leq \int_{[-A,A]^{N-1}}dy^{\prime}\int_{\R}|g_{y^{\prime}}(t+h)-g_{y^{\prime}}(t)|dt
\end{align}
where $y=(y^{\prime},t)$,$\,
y^{\prime}=(y_{1},...,y_{i-1},y_{i+1},...,y_{N}),\,t=y_{i}$ and  the function $g_{y^{\prime}}(t)$ is the $i-$ section of $f$, namely
\[
g_{y^{\prime}}(t)=f(y^{\prime},t).
\]
Since $f$ is SSNI and bounded by $L$, observe that $g_{y^{\prime}}$ is increasing for $t\leq0$, decreasing for $t\geq0$, therefore $g_{y^{\prime}}$.
Then using estimate \eqref{boundedvarineq}, we find
\begin{align*}
\int_{\mathbb{R}} |g_{y^{\prime}}(t+h)-g_{y^{\prime}}(t)|dt
\leq 2|h|L.
\end{align*}
Therefore from \eqref{FG0} we have
\begin{equation}\label{FGfirst}
\int_{Q_{A}}|f(y+he_{i})-f(y)|dy\leq
2 (2 A)^{N-1}|h|L.
\end{equation}
Now we set, for any vector $z\in \R^{N}$
\[
z^{(0)}=0, \quad
z^{(j)}=\sum_{i=1}^{j}z_{i}e_{i}, \,\,\ j=1,...,N.
\]
Then in particular $z^{(N)}=z.$ Hence we can write
\[
f(y+z)-f(y)=
\sum_{j=1}^{N}\left[
f(y+z^{(j)})-f(y+z^{(j-1)})
\right]
\]
so
\begin{align*}
\int_{Q_{A}}|f(y+z)-f(y)|dy
&\leq \sum_{j=1}^{N}\int_{Q_{A}}|f(y+z^{(j)})-f(y+z^{(j-1)})|dy
\end{align*}
and the change of variables $w=y+z^{(j-1)}$ and the fact that $z^{(j)}=z^{(j-1)}+z_{j}e_{j}$ gives
\begin{equation}\label{E22}
\int_{Q_{A}}|f(y+z)-f(y)|dy
\leq
\sum_{j=1}^{N}
\int_{Q_{A}+z^{(j-1)}}
|f(w+z_{j}e_{j})-f(w)|dw.
\end{equation}
Now, if $
\|z\|_{\infty}:=\max\left\{|z_{1}|,...,|z_{N}|
\right\}<1$, 
we easily find $
Q_{A}+z^{(j-1)}\subset Q_{A+1}$,
thus using \eqref{FGfirst}
\[
\int_{Q_{A}+z^{(j-1)}}
|f(w+z_{j}e_{j})-f(w)|dw\leq
\int_{Q_{A+1}}
|f(w+z_{j}e_{j})-f(w)|dw
\leq 2(2(A+1))^{N-1}|z_{j}|L,
\]
and \eqref{E22} yields
\begin{equation}\label{FreKol2}
\int_{Q_{A}}|f(y+z)-f(y)|dy
\leq C(A,N)L |z|.
\end{equation}
Now we need a tail integral estimate. Observe that
\begin{align*}
\int_{Q_{A}^{c}}|f(y+z)-f(y)|dy
&\leq
\int_{Q_{A}^{c}}|f(y+z)|dy
+\int_{Q_{A}^{c}}|f(y)|dy
\\ &\leq
\int_{Q_{A}^{c}+z}|f(w)|dw+
\int_{Q_{A-1}^{c}}|f(y)|dy.
\end{align*}
Since $\|z\|_{\infty}<1$, we have $
Q_{A}^{c}+z\subset Q_{A-1}^{c},$
therefore by property (A4)
\[
\int_{Q_{A}^{c}}|f(y+z)-f(y)|dy
\leq
2 \int_{Q_{A-1}^{c}}G_{M_{0}}(y)dy.
\]
Thus the latter estimate and \eqref{FreKol2} provide
\begin{align*}
\int_{\R^{N}}|f(y+z)-f(y)|dy
&=\int_{Q_{A}}|f(y+z)-f(y)|dy+\int_{Q_{A}^{c}}|f(y+z)-f(y)|dy
\\&\leq
C(A,N)L |z|+2 \int_{Q_{A-1}^{c}}G_{M_{0}}(y)dy.
\end{align*}
This means that
\[
\lim_{|z|\rightarrow 0}
\sup_{f\in\mathcal{K}}
\int_{\R^{N}}|f(y+z)-f(y)|dy\leq 2 \int_{Q_{A-1}^{c}}G_{M_{0}}(y)dy.
\]
Letting $A\rightarrow+\infty$, Lebesgue dominated convergence theorem provides
\[
\lim_{|z|\rightarrow 0}
\sup_{f\in\mathcal{K}}
\int_{\R^{N}}|f(y+z)-f(y)|dy=0.
\]
This makes the set $\mathcal {K}$ precompact in $L^1(\ren)$ by the Frechét-Kolmogorov theorem. As $\mathcal {K}$ is closed, we have that $\mathcal {K}$ is actually compact. Using the continuity of the map $S_{\tau}$ we have in particular that $S_{\tau_1}(\mathcal{K})$ is compact in $L^1(\ren)$ as well. Notice that the proof does not employ any property of the anisotropic flow.
\end{proof}

It now follows from the Schauder Fixed Point Theorem,  cf. for instance \cite{Evansbk}, Section 9,
that there exists at least  a fixed point $\phi_{\tau_1} \in \mathcal{K}$, \textit{i.\,e.,} we have  $ S_{\tau_1}(\phi_{\tau_1}) = \phi_{\tau_1}$. The fixed point is in $\mathcal{K}$, so it is not trivial because  its mass is $M$.

Iterating the equality we get periodicity for the orbit $V\nlc_{\tau_1}(y, \tau)$  starting at $\tau = 0$
from $V_{\tau_1}(y,0)=\phi_{\tau_1}(y)$:
$$
V_{\tau_1}(y,\tau+ k\tau_1) =  V_{\tau_1}(y,\tau )\quad  \forall \tau > 0,
$$
This is valid for all integers $k\geq1$. It is not a trivial orbit, $ V_{\tau_1}\not\equiv 0$.
The next result examines the role of periodic solutions.

\subsection{  Conclusion of the existence proof}
 We still need an argument to prove that the fixed point is indeed a stationary solution.

\begin{lemma}\label{lemma.periodicmeans}
Any periodic solution of mass  $M$ of our renormalized problem, like $ V_{\tau_1}$, must be stationary in time. We will write $V_{\tau_1}(y,\tau)=F_{M}(y)$.
\end{lemma}

 The proof  is similar to the arguments in \cite[Lemma 6.6]{FVV23} and  \cite[Lemma 4.2]{FVV25}.

\medskip

The continuity of the solutions like $F_{M}$  comes from Proposition \ref{prop cont}. The $C^{\infty}$ regularity of $F_{M}$ inside the positivity set can be recovered from the  continuity itself. Indeed, if $y_0$ lies in the positivity set $\Omega(F_{M})$, take a constant $c>0$ such that $F_{M}\geq c$ in a neighbourhood $B_r(y_0)$ of $y_0$. Then there is locally an upper and lower bound for $F_{M}$ in $B_r(y_0)$, thus we can apply the classical quasilinear regularity theory. Hence, the proof of Theorem \ref{fundamental solution} is complete.

\section{Asymptotic behaviour}\label{sec.asymp}

Here we establish the asymptotic behaviour of finite mass solutions, another goal of this paper.

\begin{theorem}\label{thmasympto.cs}  Assume the restrictions \eqref{H1}, \eqref{H3}, and \eqref{H4}.
Let $u(x,t)$ be the unique solution  of the Cauchy problem for equation \eqref{APM} with nonnegative initial datum  $u_{0}\in L^{1}(\R^{N})$. Let $U_{M}$ be the unique self-similar fundamental   solution with the same mass as $u_{0}$. Then,
\begin{equation}\label{L1conv}
\lim_{t\rightarrow\infty}\|u(t)-U_{M}(t)\|_{1}=\lim_{\tau\rightarrow\infty}\|v(\tau)-F_{M}\|_{1}=0.
\end{equation}
The convergence also holds in all the $L^{p}$ norms, $1< p  <  \infty$,  in the proper scale:
\begin{equation}\label{Lpconv}
\lim_{t\rightarrow\infty}t^{\frac{(p-1)\alpha}{p}}\|u(t)-U_{M}(t)\|_{p}=\lim_{\tau\rightarrow\infty}\|v(\tau)-F_{M}\|_{p}=0,
\end{equation}
where $\alpha$ is defined in \eqref{alfa}.
\end{theorem}

Solution is understood in the sense of the solutions constructed in Section \ref{ssec.prelim2}.

 To prove this result we proceed in two steps, first for bounded and compactly supported data, then for general integrable data.  Unlike the previous papers, the mixed regime requires a different argument to prove that the family $\left\{u_{\lambda}\right\}$ involved in the proof is relatively compact in $L^{1}_{loc}(\R^{N}\times(0,\infty))$.\nc

\subsection{Bounded and compactly supported data}\label{sec.asymp1}

We consider  first solutions with  bounded and  compactly supported data. We need the following auxiliary estimate.

\begin{proposition}\label{thmasympto.prel} Let us assume \eqref{H1},  \eqref{H3} and \eqref{H4}.
Let $u(x,t)$ be the unique solution  of the Cauchy problem for equation \eqref{APM} with nonnegative initial  datum  $u_{0}\in L^{1}(\R^{N})$. We also assume that $u_0$ is bounded and compactly supported in a ball $B_{R_0}(0)$ of radius $R_0$ and has mass $M$. Then, there are positive constants $M_1\ge M$ and $t_1>0$ such that for every $t\geq 0$ we have
\begin{equation*}
u(x,t)\le U_{M_1}(x,t+t_1)\,.
\end{equation*}
In terms of $v(y,\tau)$, the renormalized solution,  there are positive constants $M_1$ and $\tau_0$ such that for all large $\tau\ge\tau_0$
\begin{equation*}
v(y,\tau)\le
F_{M_1}(y).\bc
\end{equation*}
\end{proposition}
\begin{proof}
    (i) If all the exponents $m_i\ge 1$ we may argue as in the proof of Proposition 6.2 in \cite{FVV25}. We just  observe that
\begin{equation*}
U_k(x,t)=k\,U_1(k^{-\nu_1}x_1,\cdots,  k^{-\nu_N}x_N ,t), \quad k>0,
\end{equation*}
 transforms the unit-mass fundamental  solution into the fundamental solution with mass $M=M(k)>1$  on the condition that  \ $2\nu_i=m_i-1$ for all $i$, see Subsection \ref{sec scaling}. If $m_i\ge 1$ for all $i$ we see that $U_k$ increases the values of $U_1$ by a factor $k>1$ and then expands  outwards these values. We conclude that for every $t_1>0$ there exists $k=\violet k(t_1)\nc$ large enough such that  we get
$$
\|u_0\|_\infty \le U_k(x,t_1) \quad \mbox{everywhere in }  B_{R_0}(0).
$$
Since $u_0$ vanishes outside $B_{R_0}(0)$, the inequality holds in the whole space\nc. By a simple parabolic comparison we conclude that
$$
u(x,t)\le U_k(x,t+t_1)
$$
holds for all $x\in\ren$ and $t\ge 0$.

\medskip

\noindent(ii) In case there are fast exponents, the argument is more involved because the space argument of $U_k$ in formula \eqref{scal.tr} is moved outwards; since $U_1$ is decreasing along all axis directions, we cannot ensure the $U_k$ will become large enough as $k$ grows. To get our desired conclusion we examine the detailed expression
$$
U_k(x,t)=k(1+t)^{-\alpha}\,F_1( k^{-\nu_1}(1+t)^{-\sigma_1\alpha}x_1,\cdots, k^{-\nu_N}(1+t)^{-\sigma_N\alpha}x_N)
$$
and impose two conditions for a time $\bar t$:
\begin{itemize}
\item[(ii-1)] We want the vertical expansion $H=k (1+\violet \bar t\nc)^{-\alpha}$ to be large, which can be obtained
by putting
\begin{equation}\label{kL}
k(\bar t)=(1+ \bar t)^{\alpha+\ve} \qquad \mbox{with some } \ \ve>0.
\end{equation}
\item [(ii-2)] On the other hand, we want the expansion length in every space direction $L_i(k,\bar t)=k^{\nu_i}(1+\bar t)^{\sigma_i\alpha}\ge 1$.
    \end{itemize}
Both conditions  are compatible for some small $\ve$, since
$$
L_i(k(\bar t)\nc, \bar t\nc)=(1+ \bar t\nc)^{\nu_i(\alpha+\ve)}(1+\violet \bar t\nc)^{\sigma_i\alpha}=(1+\bar t\nc)^{(\nu_i+\sigma_i)\alpha}(1+ \bar t\nc)^{\ve\nu_i}=(1+\bar t)^{1/2+\varepsilon \nu_i}\nc.
$$
We only need to put 
$0<\varepsilon<
    \min_{i\in I_1}\frac{1}{-2\nu_i}$ \nc  to satisfy the expansion condition $L_i(k(\bar t)\nc, \bar t\nc)>1$.  Therefore $L_i(k(\bar t),\bar t)\rightarrow+\infty$ as $\bar t\rightarrow+\infty$ for $i\in\{1,\cdots,N\}$\nc.
Since $F_1$ is continuous and $F_1(0)>0$, there exist $T_0>0$ and $c_0>0$ such that
\[
    F_1\left(\frac{x_1}{L_1(k(\bar t),\bar t)},\cdots,\frac{x_N}{L_N(k(\bar t),\bar t)} \right)\geq c_0
\]
for every $\bar t\geq T_0$ and every $x\in B_{R_0}(0)$. Therefore,
\[
\begin{aligned}
    U_{k(\bar t)}(x,\bar t)
    \geq
    c_0(1+\bar t)^\varepsilon
\end{aligned}
\]
uniformly in $B_{R_0}(0)$. We choose $t_1>T_0$ such that
$$ c_0(1+t_1)^\varepsilon\geq \|u_0\|_\infty$$
and we fix $k_1=k(t_1)$. It follows
 \nc
  that
$$
u_0(x)\le U_{k_1}(x, t_1)\quad \mbox{uniformly in }  B_{R_0}(0).
$$  Since $u_0$ vanishes outside $B_{R_0}(0)$\nc, the inequality holds in the whole space\nc.  By a simple parabolic comparison, we conclude that
$$
u(x,t)\le U_{k_1}(x,t+ t_1)
$$
holds for all $x\in\ren$ and $t\ge 0$.
In \eqref{NewVariables}  we choose the time shift $
    t_0=t_1$
to conclude the second assertion.
\end{proof}

%


\medskip

\noindent {\sl Proof of Theorem \ref{thmasympto.cs} when $u_0$ is bounded and compactly supported.  }
For definiteness we assume that  $u_0$ is bounded and compactly supported in a ball of radius $R_0$. The proof uses an adaptation of the ``four-step method'', introduced by Kamin-V\'azquez \cite{KV88} and applied to the isotropic case, see also \cite[Theorem 18.1]{Vlibro}.


\medskip
\noindent {\bf $L^1$-convergence}.
We first prove the asymptotic convergence  for $p=1$:
\begin{equation*}
\lim_{t\rightarrow\infty}\|u(t)-U_{M}(t)\|_{L^1(\ren)}=0.
\end{equation*}

\medskip

\noindent (1) We introduce the family of \emph{rescaled} solutions given by
\[
u_{\lambda}(x,t)=
\lambda^{\alpha}u(\lambda^{\sigma_1\alpha}x_1,..., \lambda^{\sigma_N\alpha}x_N,\lambda t).
\]
The mass conservation,  the $L^{1}$-$L^{\infty}$ smoothing effect \eqref{Linfty-L1} and interpolation yield the uniform boundedness of the norms $\|u_{\lambda}(\cdot,t)\|_{p}$ for all $p\in[1,\infty]$ and $t>0$. Furthermore, using  \eqref{Energywholespace bis}  and \eqref{ai}  we have, for all $t>t_{0}>0$,\
\begin{align*}
&\int_{t_{0}}^{t}\int_{\R^{N}} \left|\frac{\partial u_{\lambda}^{m_{i}}}{\partial x_{i}}\right|^{2}dx\,d\tau=\lambda^{\alpha(2m_{i}+2\sigma_{i}-1)-1}
\int_{\lambda t_{0}}^{\lambda t}\int_{\R^{N}} \left|\frac{\partial u^{m_{i}}}{\partial x_{i}}\right|^{2}dx\,d\tau \\
&\leq \lambda^{\alpha(2m_{i}+2\sigma_{i}-1)-1}\int_{\R^{N}}\left|u(x,\lambda t_{0})\right|^{m_{i}+1}dx\le  M  \lambda^{\alpha m_i} \|u(\cdot,\lambda t_0)\|_{L^\infty}^{m_i},
\end{align*}
thus the smoothing effect \eqref{Linfty-L1} gives
\begin{equation}\label{uniformspatdervlambda}
\int_{t_{0}}^{t}\int_{\R^{N}} \left|\frac{\partial u_{\lambda}^{m_{i}}}{\partial x_{i}}\right|^{2}dx\,d\tau\le C M^{ 1+2m_i\frac{\alpha}{N}}t_0^{-\alpha m_i},
\end{equation}
an estimate that is independent of $\lambda$. Thus,   for all $i$ the derivatives $\partial_{x_{i}}(u^{m_{i}}_{\lambda})$ are equi-bounded in $L^{2}_{x,t}$ locally in time.  Moreover, the $L^{1}$-$L^{\infty}$ smoothing effect \eqref{Linfty-L1} implies that $\left\{u_{\lambda}\right\}$ is equi-bounded in $L^{\infty}$  for $t\geq\varepsilon$  with $\varepsilon>0$.

\medskip

(2) Now we prove that the family $\left\{u_{\lambda}\right\}$ is relatively compact in $L^{1}_{loc}(\R^{N}\times(0,\infty))$.  Let $B_R=B_R(0)$ be  the ball centered at the origin of $\R^{N}$ with radius $R$, $0<T_1<T_2$ and let $m^+=\max\{1,m_1,\cdots,m_N,\}$.  We have $m^+\geq 1$.  Moreover we have for any exponent $r>0$
$$
\frac{\partial}{\partial x_i}u_\lambda^{\frac{r+m^+}{2}}=\frac{r+m^+}{r+m_i}u_\lambda^{\frac{m^+-m_i}{2}}\frac{\partial}{\partial x_i}u_\lambda^{\frac{r+m_i}{2}},
$$
so by the energy estimate \eqref{Energywholespace} and the smoothing estimate \eqref{Linfty-L1} we have for $p>1$ (take $r=p-1$) and suitable constant $C_{1}$ 

\begin{align}\label{777}
\int_{T_{1}}^{T_{2}}\int_{\ren}\left|\frac{\partial}{\partial x_i } u_{\lambda}^{\frac{p-1+m^+}{2}}\right|^2\,dx\,dt&\leq  C_1\|u_\lambda\|^{m^+-m_i}_{L^\infty(\mathbb{R}^N\times (T_1,T_2))}\nc \int_{\ren} u_{ \lambda \nc }(x,T_1)^{p}\,dx\\
&\leq  C_1\|u_\lambda\|^{m^+-m_i}_{L^\infty(\mathbb{R}^N\times (T_1,T_2))}\nc \|u_\lambda(\cdot,T_1) \nc\|_{L^1}\|u_{ \lambda\nc} (\cdot,T_1)\|^{p-1}_{L^\infty}\notag\\
&\leq  C_1 \|u_0\|_{L^1}\left(C_s\|u_0\|^{2 \alpha/N}_{L^1}T^{-\alpha}_{1}\right)^{p-1+m^+-m_i}\nc,\notag
\end{align}
 where $C_s$ is the constant in \eqref{Linfty-L1}. \nc
It is problematic to apply  the Aubin-Simon's lemma (see \cite{A}, \cite{S}), so that we use a result due to  Dubinskiy (reported in Theorem 12.1, Chapter 1 in \cite{Lions libro}). It goes  as follows. In general we have three Banach spaces $X_0\subset X\subset X_1$ such that the injection $X_0\rightarrow X$ is compact. We replace $X_0$ by a set $S$ equipped with a function $\mathcal{M}:v\in S \rightarrow \mathcal{M}(v)\in \mathbb{R}^+$ such that
\begin{itemize}
\item [i)] $S\subset X\subset X_1$, \qquad $\mathcal{M}(kv)=|k|\mathcal{M}(v)\quad \forall  v\in S, \forall k\in \mathbb{R}$,
\item [ii)] the set $\left\{v\in S: \mathcal{M}(v)\leq 1\right\}$ is relatively compact in $X$,
\end{itemize}
Under these assumptions we consider the set
$$\mathcal{F}=\left\{v\in L^1_{loc}(0,T;X_1): \int_0^T \left[\mathcal{M}(v(t))\right]^{p_0}\, dt\leq C , \quad \partial_t v \hbox{ bounded in }L^{p_1} (0,T;X_1) \right\}$$
with $C>0$, $T>0$ and $1<p_i<\infty$ for $i=0,1$. Then Dubinskiy's Theorem says that $\mathcal{F}\subset L^{p_0}(0,T;X)$ and is relatively compact in $L^{p_0}(0,T;X)$.

In our case, we choose $p=2$ in the energy estimate \eqref{777}, obtaining
\[
\int_{T_{1}}^{T_{2}}\int_{\ren}\left|\nabla u_{\lambda}^{\frac{m^{+}+1}{2}}\right|^2\,dx\,dt\leq\sum_{i=1}^N C(\|u_0\|_{L^1},N,m_{i})T_{1}^{-\alpha (1+m^+-m_i)}.
\]
Moreover, using \eqref{Linfty-L1} we get
$$\int_{T_{1}}^{T_{2}}\int_{B_R} |u_\lambda|^{m^++1}\,dx\,dt\leq C(T_1,T_2, m_i,\|u_0\|_{L^1}).
$$
\nc
We take
\[
S=\left\{v\in L^{1}_{loc}(B_{R}):|v|^{\frac{m^{+}+1}{2}} \in H^{1}(B_{R})\right\}
\]
and define for all $v\in S$
\[
M(v)=\left(
\int_{B_{R}} |v|^{m^{+}+1}\,dx+
\int_{B_{R}}|\nabla |v|^{\frac{m^{+}-1}{2}}v|^2\,dx\right)^{1/(m^{+}+1)}.
\]
Then arguing as  \cite[Theorem 12.1]{Lions libro} we have that the set  $\left\{v\in S:\,M(v)\leq1\right\}$  is relatively compact in the space
\[
X=L^{s}(B_{R})\quad  \text{\,for\,all\,\,}s<\frac{m^{+}+1}{2}\cdot \frac{2N}{N-2}
\]
where $2N/(N-2)$ is the Sobolev exponent of the embedding $H^{1}\hookrightarrow L^{q}$  for $N>2$. For $N=2$, we use the compact embedding
$H^1(B_R)\hookrightarrow L^q(B_R)$ for every finite $q$\nc.  Moreover, observe that by the main equation  we have
\[
\partial_t (u_{\lambda})= \nabla\cdot \mathbf{V}
\]
 with $V_{i}=(u_{\violet \lambda \nc}^{m_{i}})_{x_{i}}$. The coordinates of the divergence term are bounded in $L^2(\ren)$ by the energy estimates \eqref{Energywholespace bis},  so we have that the derivative $\partial_t (u_{\lambda})$ is bounded in $L^{2}(T_{1},T_{2};H^{-1}(B_{R}))$. Hence we can apply Dubinskiy's Theorem with the choices
 \[
 p_{0}=m^{+}+1,\quad  p_{1}=2,\, X=L^{s}(B_{R}),\, X_{1}=H^{-1}(B_{R}),
 \]
 and we have that the family $\left\{u_{\lambda}\right\}$ is relatively compact in $L^{m^{+}+1}(T_{1},T_{2}; L^{s}(B_{R}))$. Notice that we can actually choose $s=2$, therefore the compactness also holds in $L^{2}(B_{R}\times (T_{1},T_{2}))$.
It follows that up to a subsequence $\lambda_{k}$, there is a function $\widetilde{U}$ such that \nc
\[
u_{\lambda_k}\rightarrow \widetilde{U}\text{ strongly in }L^{1}_{loc}(Q).
\]

\noindent (3a) We prove that $\widetilde{U}$ is a solution to \eqref{APM}. In order to pass to the weak limit in the weak formulation for the $u_{\lambda}$'s, we use the local $L^{1}$ convergence and uniform-in-time energy estimates of the spatial derivatives  $\partial_{x_{i}}u^{m_{i}}_{\lambda}$ for all $i=1,\cdots,N$, obtained in \eqref{uniformspatdervlambda}. Therefore, using the proof of \cite[Lemma 18.3]{Vlibro} we find that $\widetilde{U}$ solves \eqref{APM} for all $t>0$. It must have a certain mass $M_1$ at each time $t>0$.

\noindent (3b) Now we prove that the mass of $\widetilde{U}$ is just $M$. We recall that we have assumed that $u_{0}$ is bounded and compactly supported in a ball $B_{R}(0) $ with mass $M$. We may use the upper bound
constructed in  Proposition \ref{thmasympto.prel} as a supersolution \nc to make sure that no mass is lost at infinity. Indeed can argue like in the proof of \cite[Theorem 18.1]{Vlibro}.

Let $M_*>M$ and $t_1>0$ be given by
Proposition~\ref{thmasympto.prel}. Then
\[
0\leq u_{\lambda_k}(x,t)
\leq
U_{M_*}\left(x,t+\frac{t_1}{\lambda_k}\right).
\]
By self-similarity, we get
\begin{equation}\label{coda}
\lim_{R\to\infty}
\sup_k
\int_{|x|>R}
U_{M'}\left(x,t+\frac{t_1}{\lambda_k}\right)\,dx
=0.
\end{equation}
Then by \eqref{coda} for every fixed $t>0$, the family on the right-hand side is uniformly
tight in $L^1(\mathbb R^N).$ Hence, at every time $s>0$ for which
the local $L^1$ convergence holds, it can be upgraded to
\[
u_{\lambda_k}(\cdot,s)
\longrightarrow
\widetilde U(\cdot,s)
\quad\text{in }L^1(\mathbb R^N)
\]
and in  particular $
\int_{\mathbb R^N}\widetilde U(x,s)\,dx=M$.

Let now $t>0$ be arbitrary and choose such a time $s\in(0,t)$.
The $L^1$ contraction gives
\[
\|u_{\lambda_k}(\cdot,t)-\widetilde U(\cdot,t)\|_{L^1}
\leq
\|u_{\lambda_k}(\cdot,s)-\widetilde U(\cdot,s)\|_{L^1}
\longrightarrow0.
\]
Thus the convergence holds at every positive time and
$\widetilde U$ has mass $M$ for every $t>0$.

Passing to the limit in the upper estimate, we obtain
\[
0\leq\widetilde U(x,t)\leq U_{M_*}(x,t).
\]
Since $U_{M_*}(\cdot,t)\rightharpoonup M_*\delta_0$ as
$t\downarrow0$, for every $\delta>0$,
\[
\int_{|x|>\delta}\widetilde U(x,t)\,dx
\leq
\int_{|x|>\delta}U_{M_*}(x,t)\,dx
\longrightarrow0.
\]
Together with mass conservation, this proves $
\widetilde U(\cdot,t)\rightharpoonup M\delta_0$.
Therefore $\widetilde U$ is a fundamental solution of mass $M$.
\nc

\nc
If we know that such  fundamental solution is self-similar, then the uniqueness theorem would imply $\widetilde{U}(x,t)=U_M(x,t)$. If not, we have to prove it. We can employ all the argument in \cite[Subsection 18.5]{Vlibro}
applied to the Lyapunov functional
$$
J[\widetilde{U},U_M](t)=\int_{\ren} |\widetilde{U}\nc(x,t)-U_M(x,t)|\,dx
$$
and conclude that $\widetilde{U}=U_{M}$.

\violet
\nc

Moreover, the limit is independent of
the sequence $\lambda_k$, so that the whole family $\{u_\lambda\}$ converges to $U_M$ as $\lambda\rightarrow+\infty$.

\begin{remark}
$\bullet$ {\rm The proof proposed here differs from those in the previous papers \cite{FVV23} and \cite{FVV25}. However, the argument can also be applied to the purely fast and purely slow diffusion regimes\nc. 
}

$\bullet$ {\rm We stress that no    B\'enilan-Crandall estimate   \cite{BC81}  for the time derivative $\partial_{t}u$    is available (contrary to the isotropic case), Therefore, in the proof we need a novel argument to obtain relative compactness in $L^{1}_{loc}(\R^{N}\times(0,\infty))$.}
\end{remark}

\noindent {\bf $L^p$-convergence}. For every $p>1$ we can use the inequality
$$
\|u(t)-U_{M}(t)\|_{L^p}^p\le \|u(t)-U_{M}(t)\|_{L^1}\|u(t)-U_{M}(t)\|_{L^\infty}^{p-1}
$$
together with the $L^1$ convergence and the uniform estimates, $ \|U_{M}(t)\|_{L^\infty}\le C\,t^{-\alpha}$, $\|u(t)\|_{L^\infty}\le C\,(t+1)^{-\alpha}$ with constants depending also on the mass. This argument does not apply to prove $L^\infty$ convergence.
\qed

\begin{corollary}\label{as.conv.L1.g}
The results of Theorem  \ref{thmasympto.cs} are true even if the initial data $u_0\ge 0$ are only $L^{1}(\R^{N})$, not necessarily bounded and/or compactly supported.
\end{corollary}

We can use a density argument as in \cite[Subsection 18.2.2]{Vlibro} based on the $L^1$-contraction theorem, \ref{contraction}, and  the following  monotonicity with respect to the mass.

\begin{proposition}\label{prop.mon.M} The profile $F_M$ is monotone increasing with respect the mass $M$: if $0<M_{1}<M_{2}$, then $F_{M_{1}}(y)\leq F_{M_{2}}(y)\quad \forall y\in \mathbb{R}^N$.
\end{proposition}

For the proof we can argue as in Proposition 6.1 of \cite{FVV23}. We stress that the proof proposed in Proposition 4.3 of \cite{FVV25} works only on the case when all $m_i>1$.


\subsection{$L^\infty$-convergence under additional  conditions}
Actually, we have a stronger asymptotic convergence result under our initial conditions of bounded and compactly supported data.

\begin{theorem}\label{conc.as.csdata} Under the assumptions of Theorem \ref{thmasympto.cs} and the extra conditions  that $u_0$  is bounded and compactly supported, the convergence formula \eqref{Lpconv} holds for $p=\infty$:
\begin{equation}\label{con L infty}
\lim_{t\rightarrow\infty}t^{\alpha}\|u(t)-U_{M}(t)\|_{\infty}=0,
\end{equation}
where $\alpha$ is given by \eqref{alfa}.
\end{theorem}

We need the following quantitative positivity lemma contained in Lemma 5.1 of \cite{FVV23}, valid for fast diffusion and proved in the slow diffusion case in \cite{FVV25}. Here is considered in the mixed case.

\begin{lemma}\label{lem.pos}
Let $v$ be the solution of the rescaled equation \eqref{APMs} with a nonnegative SSNI initial datum $u_0$ bounded and compactly supported with mass $M>0$. Then, there exists a constant $c>0$, a time $\tau_1>0$ and a constant $r_0>0$, such that
\begin{equation*}
v(y,\tau)\ge c\quad \mbox{ for all } \ y\in  Q\nc_{r_0}(0), \ \tau>\tau_1,
\end{equation*}
where $Q_{r_0}(0)=[-r_0,r_0]^N$.
\end{lemma}

\noindent {\sl Proof.} The proof runs as in \cite[Lemma 5.1]{FVV23} if $v$ is controlled by an $L^1$-function. We observe that $v$ is nonnegative and SSNI. By Proposition \ref{thmasympto.prel}  there exists $\tau_1$ and $K_2>0$ such that $v(y,\tau)\leq F_{K_2}(y)$ for all $\tau\geq \tau_1$. Then $F_{K_2}$ plays the role of barrier in the proof of Lemma 5.1 of \cite{FVV23}. 
\qed

\begin{remark}\label{remark pos} We observe that the lemma holds if we displace the origin and we assume that $u_0$ is SSNI around some $x_0\not\equiv0$. In order to get a convenient definition of rescaled variables $v(y,\tau)$ we have to use the shifted-space transformation $y_i=(x_i-x_{0i})(t+t_0)^{-\alpha \sigma_i}$ instead of \eqref{NewVariables}.
\end{remark}



 \begin{proof}
    The proof follows the argument of Theorem~6.6 in \cite{FVV25}.
We observe that the partial monotonicity property stated in
Corollary~3.9 of \cite{FVV25} remains valid in the mixed regime.
More precisely, assume that
\[
    \text{supp } u_0
    \subset
    Q(\mathbf a)
    :=
    \prod_{i=1}^N[-a_i,a_i].
\]
Then, for every $t>0$ and every $i=1,\ldots,N$, the function
$x_i\mapsto u(x,t)$, with the other variables fixed, is
nonincreasing for $x_i>a_i$ and nondecreasing for $x_i<-a_i$.
Indeed, its proof by the Aleksandrov reflection principle uses only
the invariance of the equation under coordinate reflections and the
comparison principle and is therefore independent of the range of $m_i$.

In terms of the rescaled solution $v$, this monotonicity property
holds outside the shrinking box
\[
    Q_\tau
    =
    \prod_{i=1}^N
    \left[
        -a_i e^{-\alpha\sigma_i\tau},
        a_i e^{-\alpha\sigma_i\tau}
    \right].
\]
Since $\sigma_i>0$ for every $i$, the box $Q_\tau$ shrinks to the
origin as $\tau\to\infty$.

We can therefore repeat the contradiction argument in the proof of
Theorem~6.6 of \cite{FVV25}, using Lemma~\ref{lem.pos} and the above
partial monotonicity property. A pointwise separation of
$v(\cdot,\tau)$ from $F_M$ by a fixed positive amount produces a
separation on a set of measure bounded away from zero, contradicting
the convergence in $L^1(\mathbb R^N)$.

It remains to control the region where $F_M$ is small, which may be
unbounded in the fast and linear directions. By
Proposition~\ref{thmasympto.prel}, for all sufficiently large $\tau$,
\[
    0\leq v(y,\tau)\leq F_{M_1}(y).
\]
Since $F_{M_1}(y)\to0$ as $|y|\to\infty$, uniformly with respect to
the direction, both $v(y,\tau)$ and $F_M(y)$ are uniformly small
outside a sufficiently large ball. Inside that ball, the previous
contradiction argument applies. Consequently,
\[
    \lim_{\tau\to\infty}
    \|v(\cdot,\tau)-F_M\|_{L^\infty(\mathbb R^N)}
    =0.
\]
\end{proof}
\nc

\section{Positivity of the self-similar fundamental solutions in the fast and linear directions}\label{ssec.posit}

In this section we analyze the set of strict positivity of the self-similar fundamental solutions when $N_1+N_2>0$, \textit{i.e.} there is at least one $m_i\leq 1$.
We note that the case of propagation of positivity in the fast directions when all $m_i<1$ (\textit{i.e.,}  case $N_1>0$ and $N_3=N_2=0$)  has already been studied in  Theorem 6.1 of \cite{FVV23} and we therefore omit it here. For simplicity and readability, we restrict our attention to the case $N=3$.

Our first result  proves that positivity propagates in the fast direction starting from a point where the self-similar fundamental profile $F_M$ is positive.

\begin{proposition}\label{TH f POS 1} Let  $N=3$   with  $N_1=N_2=N_3=1$. Suppose \eqref{H1}, \eqref{H3} and \eqref{H4} are in force. Let $y^P=(y^P_1,y^P_2,y^P_3)$   be a point such that the self-similar fundamental profile $F_M(y^P)$ is positive. Then $F_M(y_1,y^P_2,y^P_3)$ is positive for $y_1\in \mathbb{R}$.
\end{proposition}

\begin{proof}
By SSNI property (see Theorem \ref{fundamental solution}) the
assumption yields
\[
    F(0,y_2^P,y_3^P)
    \geq
    F(y_1^P,y_2^P,y_3^P)>0.
\]
We may therefore start from the positivity of $F$ at
$(0,y_2^P,y_3^P)$.

Consider the time-shifted self-similar fundamental solution
\[
    V(x,t)
    =
    (1+t)^{-\alpha}
    F\bigl(
       x_1(1+t)^{-a_1},
       x_2(1+t)^{-a_2},
       x_3(1+t)^{-a_3}
    \bigr).
\]
It satisfies the equation \eqref{APM} and $V(x,0)=F(x)$.

By the continuity of $F$ and the assumption
$F(0,y_2^P,y_3^P)>0$, there exist
$\rho_1,\rho_2,\rho_3,c_0>0$ such that
\begin{equation}\label{eq:local-positivity}
    F(y_1,y_2,y_3)\geq 2c_0
\end{equation}
whenever $|y_1|\leq2\rho_1,
    |y_2-y_2^P|\leq2\rho_2,
    |y_3-y_3^P|\leq2\rho_3$. 
    
    Let us fix $ R\in(0,\rho_1),\delta_2\in(0,\rho_2),\delta_3\in(0,\rho_3)$,denote $
\lambda=\frac{1}{1-m_1},\gamma=\frac{m_1}{1-m_1}$,
and choose $\ell>0$ sufficiently small so that $
    \frac{R}{\ell}>
    \frac{1}{\sqrt{2\gamma+1}}$.

Let us consider
$
    f_\ell(x_1)
    =   \left(1+\frac{x_1^2}{\ell^2}\right)^{-\lambda}$.
Since $f_\ell^{m_1}
    =
    \left(1+\frac{x_1^2}{\ell^2}\right)^{-\gamma},$
we have
\[
    \frac{(f_\ell^{m_1})''}{f_\ell}
    =
    \frac{2\gamma}{\ell^2}
    \frac{(2\gamma+1)x_1^2/\ell^2-1}
         {1+x_1^2/\ell^2}.
\]
Consequently, there exists $c>0$ such that
\begin{equation}\label{eq:convexity-f}
    (f_\ell^{m_1})''\geq c f_\ell
    \qquad\text{in }\{|x_1|\geq R\}.
\end{equation}

Let
\[
    H(z)=(1-z^2)_+^2,
    \qquad
    G(z)=(1-z^2)_+^2.
\]
There exist constants $K_2,K_3>0$ such that
\begin{equation}\label{eq:cutoff-estimates}
    H''\geq-K_2H,
    \qquad
    (G^{m_3})''\geq-K_3G
    \qquad\text{in }\mathcal D'(\R).
\end{equation}

Fix a final time $T>0$, to be chosen sufficiently small, and set
\begin{equation}\label{eq:centers}
    b_{2,T}=(1+T)^{a_2}y_2^P,
    \qquad
    b_{3,T}=(1+T)^{a_3}y_3^P.
\end{equation}
We introduce the following lower barrier
\begin{equation}\label{eq:barrier-3d}
    \underline V(x,t)
    =
    A t^\lambda f_\ell(x_1)
    H\left(\frac{x_2-b_{2,T}}{\delta_2}\right)
    G\left(\frac{x_3-b_{3,T}}{\delta_3}\right),
    \qquad t\geq0,
\end{equation}
where $A>0$ will be chosen below. For every $t\geq0$, the barrier belongs to $L^1(\R^3)$. 

For brevity, let us  write $H=H\left(\frac{x_2-b_{2,T}}{\delta_2}\right)$ and $
G=G\left(\frac{x_3-b_{3,T}}{\delta_3}\right)$. Since $f_\ell(x_1)\geq 0 $ and $H,G\leq1$ and $m_1<1$, it follows from
\eqref{eq:convexity-f} that, for $|x_1|\geq R$,
\begin{align}
    (\underline V^{m_1})_{x_1x_1}
    &=
    A^{m_1}t^{\lambda m_1}
    H^{m_1}G^{m_1}(f_\ell^{m_1})''
    \geq cA^{m_1}t^{\lambda m_1}f_\ell HG.
    \label{eq:m1-term}
\end{align}
Since $m_2=1$, the first inequality in
\eqref{eq:cutoff-estimates} gives
\begin{align}
    (\underline V^{m_2})_{x_2x_2}
    &=
    \underline V_{x_2x_2}
    =
    A t^\lambda f_\ell G\,\delta_2^{-2}H''
    \geq
    -K_2\delta_2^{-2}A t^\lambda f_\ell HG.
    \label{eq:m2-term}
\end{align}
Finally, using the second inequality in
\eqref{eq:cutoff-estimates} together with
$f_\ell^{m_3}\leq f_\ell$ and $H^{m_3}\leq H$, we obtain
\begin{align}
    (\underline V^{m_3})_{x_3x_3}
    =
    A^{m_3}t^{\lambda m_3}
f_\ell^{m_3}H^{m_3}\delta_3^{-2}(G^{m_3})''
    &\geq
    -K_3\delta_3^{-2}A^{m_3}t^{\lambda m_3}f_\ell HG.
    \label{eq:m3-term}
\end{align}

Adding \eqref{eq:m1-term}--\eqref{eq:m3-term}
, we find
\begin{align}
    &(\underline V^{m_1})_{x_1x_1}
    +\underline V_{x_2x_2}
    +(\underline V^{m_3})_{x_3x_3}
    \nonumber\\
    &\quad\geq
    t^{\lambda m_1}f_\ell HG
    \biggl[
       cA^{m_1}
       -K_2\delta_2^{-2}A
        t^{\lambda(1-m_1)}
       -K_3\delta_3^{-2}A^{m_3}
t^{\lambda(m_3-m_1)}
    \biggr].
    \label{eq:sum-estimate}
    \nonumber\\
    &\quad=
    t^{\lambda m_1}f_\ell HG
    \left[
       cA^{m_1}
       -K_2\delta_2^{-2}At
       -K_3\delta_3^{-2}A^{m_3}
    t^{\lambda(m_3-m_1)}
    \right],
\end{align}
because $\lambda(1-m_1)=1$. Since $m_1<1$, we choose $A>0$ sufficiently small so that
\begin{equation}\label{eq:choice-A}
    cA^{m_1}\geq2\lambda A.
\end{equation}
Next, we choose $T>0$
sufficiently small so that
\begin{equation}\label{eq:choice-T}
    K_2\delta_2^{-2}AT
    +
    K_3\delta_3^{-2}A^{m_3}
    T^{\lambda(m_3-m_1)}
    \leq\frac{c}{2}A^{m_1}.
\end{equation}
Using  \eqref{eq:sum-estimate}--\eqref{eq:choice-T}  and observing  that $
    \underline V_t
    =
    \lambda A t^{\lambda-1}f_\ell HG
    =
    \lambda A t^{\lambda m_1}f_\ell HG$,
    (because  $\lambda-1=\lambda m_1$),
we get
\begin{equation}\label{eq:subsolution}
    \underline V_t
    \leq
    (\underline V^{m_1})_{x_1x_1}
    +\underline V_{x_2x_2}
    +(\underline V^{m_3})_{x_3x_3}
\end{equation}
in the weak sense in $
    \{|x_1|\geq R\}\times\R^2\times(0,T]$.

We now verify the conditions needed to compare $\underline V$ and
$V$. On the initial boundary,
\[
    \underline V(x,0)=0\leq F(x)=V(x,0).
\]
On the lateral boundary $x_1=\pm R$, the barrier can be positive
only when $
    |x_2-b_{2,T}|\leq\delta_2$ and
 $
    |x_3-b_{3,T}|\leq\delta_3$.
After decreasing $T$ further, if necessary, we may ensure that, for
every $0\leq t\leq T$ and every point in this set, the point $
    \left(
       \pm R(1+t)^{-a_1},
       x_2(1+t)^{-a_2},
       x_3(1+t)^{-a_3}
    \right)
$
belongs to the positivity box described in
\eqref{eq:local-positivity}. This is possible because
\[  b_{2,T}\longrightarrow y_2^P,
    \qquad b_{3,T}\longrightarrow y_3^P
    \qquad\text{as }T\downarrow0.
\]
We also require $(1+t)^{-\alpha}\geq\frac12$ in $[0,T]$, to have
\begin{equation}\label{eq:V-boundary-estimate}
    V(\pm R,x_2,x_3,t)\geq c_0
\end{equation}
whenever $|x_2-b_{2,T}|\leq\delta_2$,$|x_3-b_{3,T}|\leq\delta_3$ and $0\leq t\leq T$. Decreasing $T$ once more, we may assume that
\begin{equation}\label{eq:barrier-boundary-estimate}
    A T^\lambda f_\ell(R)\leq c_0.
\end{equation}
Estimates \eqref{eq:V-boundary-estimate} and
\eqref{eq:barrier-boundary-estimate} imply
\[
    \underline V(\pm R,x_2,x_3,t)
    \leq
    V(\pm R,x_2,x_3,t).
\]
Outside the support of the barrier, the same inequality
is immediate because $\underline V=0$ and $V\geq0$.

Set
\[
    \Omega_+=(R,+\infty)\times\R^2,
    \qquad
    \Omega_-=(-\infty,-R)\times\R^2.
\]
Applying the $L^1$ comparison principle in the unbounded domains
$\Omega_+$ and $\Omega_-$ separately (the arguments in the proof of Lemma \ref{comparisboundedunbound}  apply to $V$ and $\underline V$), we obtain
\begin{equation}\label{eq:comparison}
    \underline V(x,t)\leq V(x,t)
    \qquad
    \text{for }|x_1|\geq R,\quad 0\leq t\leq T.
\end{equation}

Now we evaluate \eqref{eq:comparison} at time $T$ and at $x_2=b_{2,T}$ and $x_3=b_{3,T}$:
$$(1+T)^{-\alpha}
    F\bigl(
       x_1(1+T)^{-a_1},
       y_2^P,
       y_3^P
    \bigr)
    =
    V(x_1,b_{2,T},b_{3,T},T)
    \geq
    A T^\lambda f_\ell(x_1)>0$$
for $|x_1|\geq R$. Therefore,
\[
    F(y_1,y_2^P,y_3^P)>0
    \qquad\text{whenever}\qquad
    |y_1|\geq R(1+T)^{-a_1}.
\]
Using the SSNI property of $F$ (see Theorem \ref{fundamental solution}) we conclude that
\[
    F(y_1,y_2^P,y_3^P)>0
    \qquad\text{for every }y_1\in\R.
\]
\end{proof}

\begin{remark}
\begin{itemize}
\item
 We point out that our proof of propagation in the fast direction differs from that given in Theorem~6.1 of \cite{FVV23}. Indeed, while the proof of Theorem~6.1 in \cite{FVV23} applies to the case $N\geq 1$, $N_1\geq 1$, and $N_2=N_3=0$, and can be extended to the case $N\geq 1$, $N_1,N_2\geq 1$, and $N_3=0$, it does not extend to the case $N_3\geq 1$.
\item Proposition~\ref{TH f POS 1} holds when $N=2$ and when $N_1>0$ and either $N_2=0$ or $N_3=0$.
\end{itemize}
\end{remark}
\nc
\medskip

 In the next proposition we prove that positivity propagates in the linear direction starting from a point where the solution $U_M$ is positive.
\begin{proposition}\label{TH f POS 3}
Let $N=3$ with $N_1=N_2=N_3=1$. Suppose that \eqref{H1}, \eqref{H3} and \eqref{H4} are in force. Let $P=x^P=(x^P_1,x^P_2,x^P_3)$ be a point and $t_0>0$ a time such that the self-similar fundamental solution $U_M(P,t_0)$ is positive. Then $U_M( x^P_1, x_2, x^P_3,t)$ is positive for all $x_2\in \mathbb R$ and $t\geq t_0$.
\end{proposition}

\begin{proof} The proof is divided into steps.

\smallskip

\noindent $\bullet$ \textit{Step 1. Comparison with a suitable function.}  Suppose that $P=x^P=(x^P_1,x^P_2,x^P_3)$ is a point such that the self-similar fundamental solution $U$ is positive at time $t_0$, i.e. $$U(x_1^P,x^P_2,x^P_3,t_0)>0,$$ then $U(x_1,x_2,x_3, t_1)\geq c_0>0$ for a suitable $t_1<t_0$ and  $x=(x_1,x_2, x_3)\in D_{R'}(P):=\{x: |x_i-x_i^P|<R' \quad \hbox{ for }i=1,2,3\}$ with a suitable $c_0>0$.  Let us consider a function $u_0(x)=c_0$ in $D_{R''}(P)$ with $R''<R'$ and zero otherwise. Let $u(x,t)$ be solution of \eqref{APM} for $t>\violet t_1 \nc $ starting from $u(x,t_0)=u_0(x)$.
It will be convenient to change  coordinates and put $z=x-x^P$ and $s=t-\violet t_1 \nc$, so that the we work with the function $\bar u(z, s )=u(z+x^P,s+\violet t_1 \nc)$. Then the  support of the initial data $\bar u(z,0)$ is centered at $z=0$ at $s=0$.
We stress that
\begin{itemize}
\item[(i.a)]  $U(x,t)\geq u(x,t)$ for all $x$ and $t\geq \violet t_1 \nc$ by comparison principle
, where $u(x,t)= \bar u(x -x^P,t-\violet t_1 \nc)\nc$ for all $x$ and  $t\geq \violet t_1 \nc$.
\item[(i.b)] $\bar u(z,s)$ is SSNI w.r.t. $z$ by Proposition \ref{Prop 3}  for every $s\geq 0$.
\end{itemize}
Then it is enough to prove the positivity of $u$  on the line $x_1=x_1^P$ and $x_3=x_3^P$, namely  the positivity of $\bar u$  on the line $z_1=z_3=0$.

\smallskip

\noindent $\bullet$ \textit{Step 2. Proof of positivity of  $\bar u$ in the linear diffusion directions.}

\smallskip

\noindent (i) First we integrate with respect to fast and slow variables. We observe that
\begin{equation}
V(z_2, s )=\int_{\mathbb{R}^{2}}{\bar u}( z_1, z_2, z_3,s)\, d z_1\,d z_3=
\int_{\mathbb{R}^{2}}{u}( x_1, z_2+x_2^P,x_3, s + t_0)\, d x_1\,d x_3
\end{equation}
is a solution of the heat equation in $\mathbb{R}$ (as a function in the coordinate of linear diffusion). It is given by convolution of the Gaussian kernel with the initial data $V(z_2,0)$. Hence, $V(z_2,s)$ is positive for every $z_2\in\mathbb{R}$ and every $ s>0$ and it belongs to $L^1(\mathbb{R})$ for all $ s>0$. Moreover, it decays like an exponential raised to a square distance when $ |z_2|\to+\infty$.

We prove that $V$ is a solution of the heat equation. Let $\eta\in C_c^\infty(\mathbb R\times(0,T))$. Choose a function
$\chi\in C_c^\infty(\mathbb R)$ such that $
0\leq\chi\leq1,\chi=1$ in $[-1,1],\operatorname{supp}\chi\subset[-2,2]$,
and set $\chi_R(x_1)=\chi\left(\frac{x_1}{R}\right)$.
Thus $
    |\chi_R''(x_1)|
    \leq \frac{C}{R^2}$,
and $\chi_R''$ is supported in $
    \{x_1:R\leq |x_1|\leq2R\}$.

By Theorem  \ref{P uniq  comp supp} we know that $u(x,t)=0$ for $|x_3|>R(T)$ for $0<t<T$. We also choose $\rho_T\in C_c^\infty(\mathbb R)$ such that $0\leq\rho_T\leq1,\rho_T=1$ in a neighbourhood of $[-R(T),R(T)]$.
We use in the weak formulation the test function $
    \Phi_R(x,t)
    =
\eta(x_2,t)\chi_R(x_1)\rho_T(x_3)$. Since $m_2=1$, the weak formulation gives
\begin{align}
0={}&
\int_0^T\int_{\mathbb R^3}
u\,\partial_t\eta\,
\chi_R\rho_T\,dx\,dt
\notag
+
\int_0^T\int_{\mathbb R^3}
u^{m_1}\eta\,
\chi_R''\rho_T\,dx\,dt
\notag\\
&+
\int_0^T\int_{\mathbb R^3}
u\,\partial_{x_2x_2}\eta\,
\chi_R\rho_T\,dx\,dt+
\int_0^T\int_{\mathbb R^3}
u^{m_3}\eta\,
\chi_R\rho_T''\,dx\,dt.
\label{eq:marginal-cutoff}
\end{align}

The last term in \eqref{eq:marginal-cutoff} vanishes. Indeed,
$\rho_T''$ is supported outside a neighbourhood of
$[-R(T),R(T)]$, whereas
$u^{m_3}(x,t)=0$ if $|x_3|\geq R(T).
$

We next consider the term generated by the cutoff in the fast
direction. Since $u$ is bounded, say $0\leq u\leq L$, we have $
    u^{m_1}\leq L^{m_1}$.
If $K\subset\mathbb R\times(0,T)$ is a compact set containing the
support of $\eta$, then
\begin{align*}
&\left|
\int_0^T\int_{\mathbb R^3}
u^{m_1}\eta\,
\chi_R''\rho_T\,dx\,dt
\right|\leq
\frac{C L^{m_1}}{R^2}
\int_{\operatorname{supp}\eta}
\int_{\{R\leq|x_1|\leq2R\}}
\int_{\operatorname{supp}\rho_T}
1\,dx_3\,dx_1\,dx_2\,dt
\leq
\frac{C_T}{R}
\longrightarrow0
\end{align*}
as $R\to\infty$.
Since $\rho_T=1$ on the slow support of $u$ and
$\chi_R\to1$ pointwise, dominated convergence yields
\begin{align*}
\int_0^T\int_{\mathbb R^3}
u\,\partial_t\eta\,
\chi_R\rho_T\,dx\,dt
\longrightarrow
\int_0^T\int_{\mathbb R}
V(x_2,t)\partial_t\eta(x_2,t)\,dx_2\,dt,
\end{align*}
and similarly
\begin{align*}
\int_0^T\int_{\mathbb R^3}
u\,\partial_{x_2x_2}\eta\,
\chi_R\rho_T\,dx\,dt
\longrightarrow
\int_0^T\int_{\mathbb R}
V(x_2,t)\partial_{x_2x_2}\eta(x_2,t)\,dx_2\,dt.
\end{align*}

Passing to the limit as $R\to\infty$ in
\eqref{eq:marginal-cutoff}, we obtain
\[
    \int_0^T\int_{\mathbb R}
    V(x_2,t)
    \left(
        \partial_t\eta(x_2,t)
        +
        \partial_{x_2x_2}\eta(x_2,t)
    \right)
    dx_2\,dt
    =0.
\]
Therefore $V$ is a solution to the one-dimensional heat equation.

\nc
\smallskip

\noindent (iii) Fix $\bar s \violet > \nc0$ and assume $\bar z_2$ s.t. $\bar u (0, \bar z_2,0, \bar s)=0$. Then by  the SSNI property $\bar u (z_1, \bar z_2,z_3, \bar s)=0$ for all $z_1,z_3 \in\mathbb{R}$ and then $V(\bar z_2,\bar s )=0$. This is a contradiction. We can conclude that $U(x_1^p,x_2,x_3^P,t)>0$ for all $x_2$ and for $t>t_1$ and, in particular, for $t\geq t_0$. \nc
\end{proof}


\begin{remark}\label{Remark 2}
We observe that our previous strategy can be adapted to any dimension \nc any dimension $N\geq 2$ when $N_2>0$ and either $N_1$ or $N_3$ is not zero. Moreover, we observe that the above proposed proof works with minor changes for a general continuous solution, not only for the fundamental solutions.
\end{remark}


We can give a more precise description of the geometry of the
positivity set $\Omega(F_M)$ in the case $N=3$ and $N_1=N_2=N_3=1$.
\begin{proposition}\label{Pro geom pos}
  Let $N=3$ with $N_1=N_2=N_3=1$. Suppose that \eqref{H1}, \eqref{H3} and \eqref{H4} are in force. There exists $R_3>0$ such that the set of positivity of $F_M$ is $$  \Omega(F_M)
        =
    \mathbb{R}^2\times(-R_3,R_3).$$

\end{proposition}
\begin{proof} \nc
Since $F_M$ is nonnegative, SSNI, and has positive mass $M$, it is
not identically zero. Its separate monotonicity therefore implies $
    F_M(0,0,0)>0$.
Let us define
\[
    J_3
    =
    \left\{
        y_3\in\mathbb{R}:
        F_M(0,0,y_3)>0
    \right\}.
\]
Since $F_M$ is even and nonincreasing with respect to $|y_3|$, the
set $J_3$ is an interval centered at the origin. Moreover, the
continuity of $F_M$ implies that $J_3$ is open, while Theorem \ref{fundamental solution} implies that it is bounded.
Consequently, there exists $R_3>0$ such that $
    J_3=(-R_3,R_3)$. For each $y_3\in\mathbb{R}$, define the section
\[
    \Omega_{y_3}
    =
    \left\{
        (y_1,y_2)\in\mathbb{R}^2:
        F_M(y_1,y_2,y_3)>0
    \right\}.
\]
By definition, we get
$
    \Omega(F_M)
    =   \bigcup_{y_3\in\mathbb{R}}
\Omega_{y_3}\times\{y_3\}$.
We first observe that
\[
    \Omega_{y_3}\neq\varnothing
    \quad\Longrightarrow\quad
    y_3\in J_3.
\]
Indeed, if $(y_1^0,y_2^0)\in\Omega_{y_3}$, then $F_M(y_1^0,y_2^0,y_3)>0$.
By the separate monotonicity of $F_M$ with respect to $|y_1|$ and
$|y_2|$, we have
\[
    F_M(0,0,y_3)
    \geq
    F_M(y_1^0,y_2^0,y_3)>0.
\]
Hence $y_3\in J_3$. It follows that $
    \Omega(F_M)
    =
    \bigcup_{y_3\in J_3}
 \Omega_{y_3}\times\{y_3\}$.
We now fix $y_3^0\in J_3$. Since
\[
    F_M(0,0,y_3^0)
    =
    U_M(0,0,y_3^0,1)>0,
\]
Proposition~\ref{TH f POS 3} yields
\[
    F_M(0,y_2,y_3^0)
    =
U_M(0,y_2,y_3^0,1)>0
    \qquad
    \text{for every }y_2\in\mathbb{R}.
\]

Fix now an arbitrary $y_2^0\in\mathbb{R}$. Since $F_M(0,y_2^0,y_3^0)>0$,
Proposition~\ref{TH f POS 1} gives
\[
F_M(y_1,y_2^0,y_3^0)>0
    \qquad
    \text{for every }y_1\in\mathbb{R}.
\]
Since $y_2^0$ was arbitrary, we conclude that
\[
F_M(y_1,y_2,y_3^0)>0
    \qquad
    \text{for every }(y_1,y_2)\in\mathbb{R}^2.
\]
Thus $\Omega_{y_3^0}=\mathbb{R}^2$. Since $y_3^0\in J_3$ was arbitrary, it follows that the positivity set has the precise geometry $
        \Omega(F_M)
        =
\mathbb{R}^2\times J_3
        =        \mathbb{R}^2\times(-R_3,R_3)$. 
\end{proof}
\nc
\begin{remark} The argument in the preceding remark also yields a complete
characterization of the positivity set in dimension $N=2$, since
Propositions~\ref{TH f POS 1} and~\ref{TH f POS 3} remain valid in
this dimension. Indeed, arguing as in the case $N=3$, and up to
a relabeling of the spatial variables, we obtain the following three
possibilities.

If $N_1=N_2=1,$ and $
N_3=0$,
then both directions exhibit infinite propagation, and therefore
$  \Omega(F_M)=\mathbb{R}^2$.
If $N_1=N_3=1$ and $N_2=0$,
then there exists $R_2>0$ such that
\[
    \Omega(F_M)
    =
    \mathbb{R}\times(-R_2,R_2).
\]

Finally, if $N_2=N_3=1$ and $N_1=0$,
then, arguing analogously, there exists $R_2>0$ such that
\[
    \Omega(F_M)
    =
    \mathbb{R}\times(-R_2,R_2).
\]
\end{remark}
Finally, we can give the following result, characterizing the positivity in the linear and fast direction of any solution $u$ to the Cauchy problem.
\section{Numerical simulations}\label{sez num}

The following numerical evolution illustrates the qualitative difference
between the two diffusion regimes and the approach towards stationary
profiles of the rescaled equation. Although both solutions appear to
approach a stationary configuration for large rescaled times, their low
superlevel sets exhibit markedly different transverse behaviour,
consistently with the analytically established geometry of the
corresponding positivity sets. For $(m_1,m_2)=(1/2,1)$, the
corresponding positivity set is all of $\mathbb{R}^2$, whereas for
$(m_1,m_2)=(1/2,3/2)$ propagation is instantaneous in the fast
direction $y_1$ and finite in the slow direction $y_2$.
The plotted low-level contours illustrate these different geometries,
but are not numerical determinations of positivity-set boundaries.

The simulations use a conservative finite-volume method on a uniform
$121\times121$ Cartesian grid in $[-20,20]^2$, with zero total-flux
boundary conditions and backward Euler time stepping (initial time
step $\Delta\tau=0.2$, reduced when needed for nonlinear convergence).
The singular fast-diffusion mobility is approximated by regularized
divided differences with regularization parameter $10^{-9}$.
The initial datum is the cell-average discretization of
$\mathbf{1}_{[-1,1]^2}$, with total mass $4$.
The relative mass-conservation error remained below
$1.1\times10^{-13}$ in all numerical runs.
Between $\tau=80$ and $\tau=100$, the relative discrete $L^1$
change was $8.76\times10^{-16}$ for $m_2=1$ and
$8.76\times10^{-15}$ for $m_2=3/2$, indicating apparent
stationarity on the computational domain, without constituting
a convergence proof.
Mesh refinement to $161\times161$ cells and domain enlargement to
$[-30,30]^2$ (using $181\times181$ cells to retain a comparable
mesh width) preserve the qualitative contrast between the two
regimes. Some of the lowest contours are unresolved or truncated,
and no claim of uniform contour convergence is made.

\begin{figure}[!htbp]
\centering
\includegraphics[width=1\linewidth]{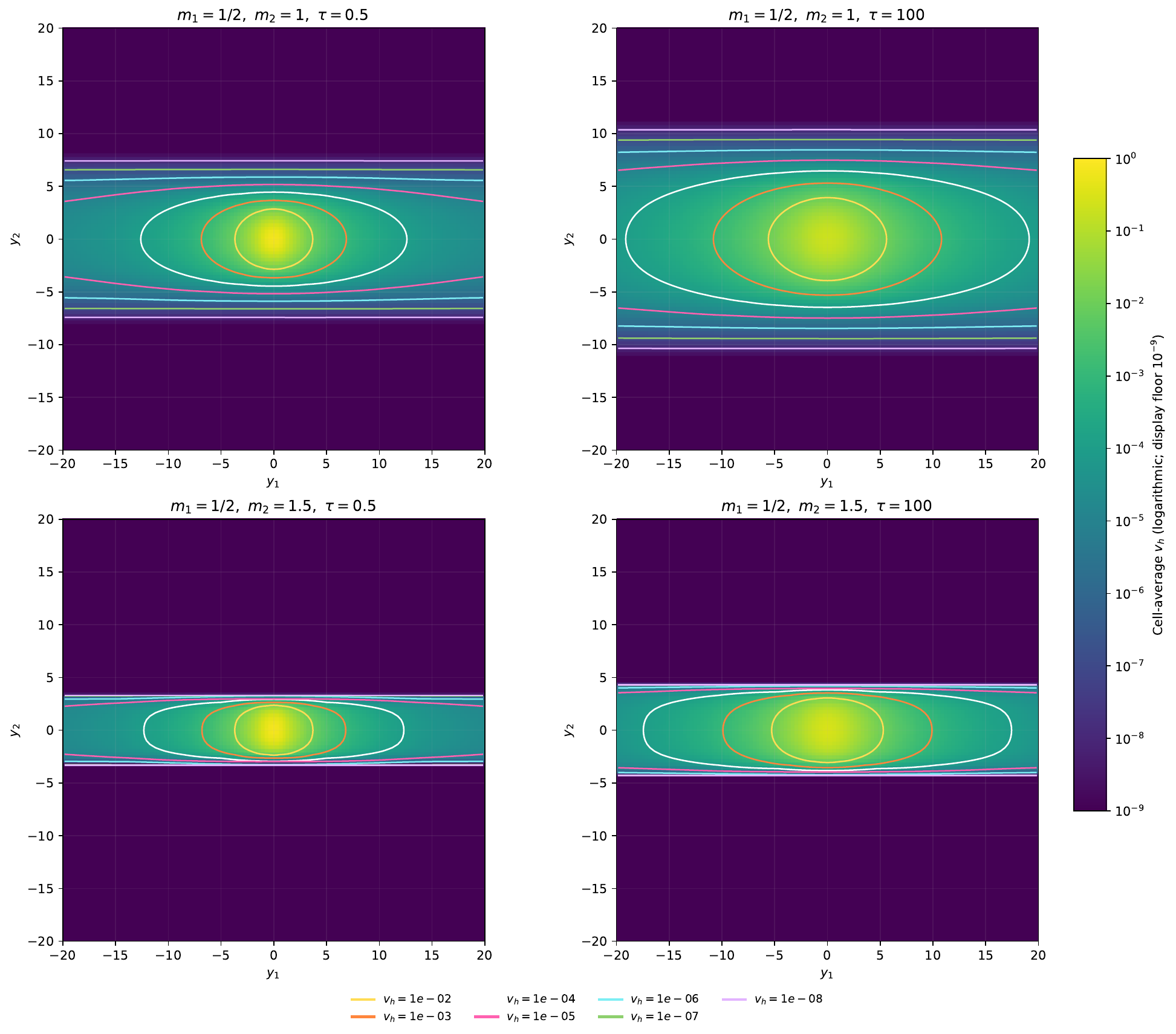}
\vspace{-2mm}
\caption{Qualitative rescaled evolution for $m_1=1/2$,
with $m_2=1$ (top) and $m_2=3/2$ (bottom),
at $\tau=0.5$ and $\tau=100$.
The large-time profiles appear stationary in the
fast--linear and fast--slow diffusion regimes.
Coloured curves indicate positive level contours
$v_h=\varepsilon$, $\varepsilon=10^{-2},\ldots,10^{-8}$,
not positivity-set boundaries, and are truncated
at the computational boundary.
The logarithmic colour scale spans $[10^{-9},1]$;
numerical zeros and smaller positive values share
the lowest colour.}
\label{fig:anisotropic-propagation}
\end{figure}

\newpage\section{Comments and open problems}

 In what follows, we explicitly highlight the main differences between the proofs and the methods developed here  for the general anisotropic mixed case and those presented in our previous papers \cite{FVV23} and \cite{FVV25}   which dealt with particular types of diffusion.
 \begin{itemize}

\item Section \ref{preliminaries} is mostly as in the previous papers. The only difference lies in the sign of the exponents of the scaling \eqref{scal.tr}. Here it may change depending on the value of $m_i-1$.

\item Section \ref{ssec.prelim2}: the construction of the solutions of the  Cauchy problem and the proof of their properties require some modifications with respect to papers \cite{FVV23} and \cite{FVV25}.  The  solution of the Cauchy Problem  \eqref{APM}-\eqref{IC} is obtained by two different constructions by upper (as in the previous papers) and lower approximation. This last construction is needed in the proof of the barrier comparison of Theorem \ref{thm.barr}. Then we proved a new result contained in Theorem \ref{P uniq  comp supp} to compare the ordered solutions using the more restrictive assumption  \eqref{H2 bis}. As a consequence we get the uniqueness of the two constructions and the conservation of the  mass  when \eqref{H2 bis} is in force.

    Finally, Proposition \ref{Lemma cont supp} is one of the new results of the paper and is specific to the mixed regime\nc: the control of the support of solutions with a nonnegative bounded and compactly supported initial datum  only in the directions $\mathbf{e_i}$ with $i\in I_3$.

\item The construction of  the barrier in Subsection \ref{sec.upper} covering the mixed case  constitutes a new interesting  contribution of the present paper since it applies to all types of directions: fast, linear and slow\nc. In the previous paper \cite{FVV23} on  fast diffusion the barrier holds only in the case when all $m_i<1$. The proof of existence of the fundamental solutions contains a substantial difference in the fixed point argument used in the proof in \cite{FVV23} and in \cite{FVV25}.

 \item   In Section \ref{sec.asymp} the proof of Proposition \ref{thmasympto.prel}  is more involved in the mixed regime than in the purely slow diffusion case, because in the rescaling \eqref{Tk} the space argument is moves outwards; then it requires a new strategy. Finally, in the proof of Theorem \ref{thmasympto.cs}  the mixed regime requires a different argument to prove that the family $\left\{u_{\lambda}\right\}$ in question is relatively compact in $L^{1}_{loc}(\R^{N}\times(T_1,T_2))$.

 \item  Section \ref{ssec.posit} is specific to the mixed diffusion regime. Indeed, in the fast diffusion case, positivity propagates  throughout the whole space, whereas in the slow diffusion case, solutions corresponding to bounded and compactly supported initial data remain compactly supported for all positive times. In the mixed regime, Proposition \ref{Lemma cont supp} shows that the support remains compact in the slow diffusion directions ${e_i}$ with $i\in I_3$. On the other hand, one expects positivity to propagate along the fast and linear diffusion directions $e_i$ with $i\in I_1\cup I_2$. At present, however, we have only obtained partial results in this direction.\nc

\item  Unlike in the previous papers, the approximation procedure is carried out in full detail to highlight the key ideas, identify the main difficulties, and explain how they can be overcome.\nc

\end{itemize}

\noindent $\spadesuit$  We close this section by outlining some open problems and possible directions for future research\nc.

\begin{itemize}
\item An open problem is to prove the results of this paper under assumption \eqref{H2} instead of \eqref{H2 bis} (see for example, Theorem \ref{P uniq  comp supp}). 
 This question is also related to assumption \eqref{H4}, which guarantees continuity.\nc  

\item   This paper leaves open the alternative case where $N>2$ and $\sum_{i=1}^N m_i\le  N-2$ plus $0<m_i<1$, where the same   self-similarity analysis and its consequences do not apply\nc.

\item A similar analysis should apply to the mixed diffusion regime for the anisotropic $p$-Laplacian model
\begin{equation}\label{APLs}
\partial_t u=\sum_{i=1}^N  \partial_{x_i}(|\partial_{x_i} u|^{p_i-2}\partial_{x_i} u),
\end{equation}
with $p_i>2$ for some $i$ (slow diffusion), some other $i$ with $1<p_i<2$ fast diffusion, and possibly  also some $i$ with $p_1=2$ (linear diffusion). The  computations must be similar but the rigorous justification must be done. The fast diffusion  case has been studied in \cite{FVV21}. Comparison with the results in the fast case of the porous medium equation can be found in \cite{FVV23}.

Vespri and collaborators have been working  this model with $p_i>2$ (slow diffusion), and some structural conditions, see  \cite{CMV23} and references. The type of questions they address is different and so are the tools. Thus, they discuss regularity questions  like the parabolic version of the Harnack inequality and the intrinsic geometry. They also study the existence and properties of the Barenblatt solutions but not the uniqueness, free boundaries or asymptotic behaviour. The fast diffusion version of that model was studied by us in \cite{FVV21}, the different type of propagation speed implies quite different qualitative behaviour.

\end{itemize}

\section*{Acknowledgments}
The research of J.~L.~V\'azquez has been partially funded by grants PID2021-127105NB-I00 and CNS2024-154515   from Agencia Estatal de Investigación, AEI, of the Spanish Ministry of Science, Innovation and Universities.
F. Feo is  partially supported by GNAMPA-INdAM project 2026 ``Processi di diffusione non-lineari: regolarit\'a e classificazione delle soluzioni"  - CUP E53C25002010001. B. Volzone  is  partially supported by GNAMPA-INdAM project 2026 `` Optimizaztion problems and geometrical and qualitative aspects of PDEs"  - CUP E53C25002010001.

\bigskip

\textbf{Use of AI tools}


The authors acknowledge the use of AI tools for the numerical simulation in Section \ref{sez num} and for the construction of the barrier used in the proof of Theorem~\ref{TH f POS 1}. All mathematical arguments and proofs in the final manuscript were checked and written by the authors.

\nc

\end{document}